\documentclass[11pt,reqno]{amsart}
\usepackage{fontspec}
\usepackage{unicode-math}
\ifdefined
\newcommand{\titlebreak}{\\}
\else
  \usepackage{amssymb}
  \newcommand{\titlebreak}{}
\fi
\usepackage[a4paper,hmargin=30mm,vmargin=26mm]{geometry}
\usepackage{etoolbox}
\usepackage[hidelinks]{hyperref}
\makeatletter
\renewcommand{\@settitle}{\begin{center}
  \sffamily\bfseries\fontsize{16}{20}\selectfont\@title\par
\end{center}}
\renewcommand{\section}{\@startsection{section}{1}{\z@}
  {1.05\baselineskip \@plus 2pt}{.45\baselineskip}
  {\normalfont\sffamily\large\bfseries\raggedright}}
\renewcommand{\subsection}{\@startsection{subsection}{2}{\z@}
  {.85\baselineskip \@plus 2pt}{.25\baselineskip}
  {\normalfont\sffamily\bfseries\raggedright}}
\renewcommand{\@secnumfont}{\bfseries}
\patchcmd{\abstract}{\scshape}{\sffamily\bfseries}{}{}
\patchcmd{\@maketitle}{\dimen@34\p@}{\dimen@20\p@}{}{}
\AtBeginEnvironment{proof}{\@beginparpenalty=10000\relax}
\renewcommand{\ps@headings}{\ps@empty
  \def\@evenhead{\normalfont\sffamily\scriptsize
    \rlap{\thepage}\hfil\leftmark\hfil}
  \def\@oddhead{\normalfont\sffamily\scriptsize
    \hfil\rightmark\hfil\llap{\thepage}}
  \let\@mkboth\markboth}
\makeatother
\newtheoremstyle{result}{}{}{\itshape}{}{\sffamily\bfseries}{.}{.5em}{}
\newtheoremstyle{illustration}{}{}{}{}{\sffamily\bfseries}{.}{.5em}{}
\theoremstyle{result}
\newtheorem{theorem}{Theorem}[section]
\newtheorem{lemma}[theorem]{Lemma}
\newtheorem{corollary}[theorem]{Corollary}
\theoremstyle{illustration}

\theoremstyle{result}
\newtheorem{proposition}[theorem]{Proposition}
\newtheorem*{main}{Theorem A}
\newtheorem*{criterion}{Theorem B}
\newtheorem*{profile}{Theorem C}
\newtheorem*{lavertest}{Theorem D}
\theoremstyle{illustration}
\newtheorem{remark}[theorem]{Remark}

\newcommand{\Fin}{\mathrm{Fin}}
\newcommand{\Exh}{\mathrm{Exh}}
\newcommand{\Pow}{\mathcal P}
\newcommand{\Inc}{\mathrm{Inc}}
\newcommand{\A}{\mathcal A}
\newcommand{\Q}{\mathbb Q}
\newcommand{\LL}{\mathbb L}
\newcommand{\D}{\mathcal D}
\newcommand{\M}{\mathcal M}
\newcommand{\N}{\mathcal N}
\newcommand{\add}{\operatorname{add}}
\newcommand{\Fn}{\operatorname{Fn}}
\newcommand{\cov}{\mathrm{cov}}
\newcommand{\cof}{\mathrm{cof}}
\newcommand{\cf}{\mathrm{cf}}
\newcommand{\hw}{\mathfrak h(\omega)}
\newcommand{\coin}{\mathrm{coin}}
\newcommand{\last}{\mathrm{last}}
\newcommand{\stem}{\mathrm{stem}}
\newcommand{\succset}{\mathrm{Succ}}
\newcommand{\ran}{\mathrm{ran}}
\newcommand{\rk}{\mathrm{rk}}
\newcommand{\pure}{\mathrm{Pure}}
\newcommand{\cat}{\mathbin{{}^\frown}}
\newcommand{\bb}{\mathfrak b}
\newcommand{\dd}{\mathfrak d}
\newcommand{\cc}{\mathfrak c}
\newcommand{\hh}{\mathfrak h}

\newcommand{\ttt}{\mathfrak t}
\newcommand{\om}{\omega^\omega}
\newcommand{\res}{\mathbin{\upharpoonright}}
\newcommand{\gen}[2]{\langle #1\rangle_{#2}}
\newcommand{\sm}{\mathbin{\triangle}}
\newcommand{\ft}[1]{[#1]^{<\omega}}
\newcommand{\forces}{\Vdash}
\hypersetup{pdftitle={Bounded topologies on old ideals in Hechler, Brendle and Laver extensions},
 pdfauthor={Lia Yoffe}}
\title[Bounded topologies on old ideals]{Bounded topologies on old ideals \titlebreak in Hechler, Brendle and Laver extensions}
\author{\NoCaseChange{Lia Yoffe}}
\date{27 December 2026. Revised 1 January 2027 (version 2)}
\thanks{I used generative AI (OpenAI and Google Gemini) to search the
literature, develop and check parts of the proofs, and
draft and revise this paper.}
\begin{document}
\begin{abstract}
Let \(I\) be an ideal on \(\omega\) in \(V\). After one standard Hechler,
full Brendle or standard Laver step followed by any finite support
iteration of \(\sigma\)-linked orders, the bounded topology on the
ideal generated by \(I\) is metrisable exactly when \(I\) has a largest
member modulo finite sets. The same criterion governs first countability
on the finite sets.

In the one-step extension \(M\), the coinitiality under eventual
domination of the reals dominating \(V\) is \(\dd^V\) for Hechler and
Brendle forcing and \(\cf^M(\bb^V)\) for Laver forcing. For previously
metrisable ideals without a largest member modulo finite, this
coinitiality bounds the character on the finite sets from below even
after the iteration.
For Laver forcing we give a map on old strictly increasing functions.
A family in \(V\) has coinitial image exactly when it is unbounded in \(V\).

In ZFC, first countability on the finite sets is equivalent to
nonmeagreness of \(I\) in an analytic P-ideal with its Polish topology.
In this case the submeasure metric on the finite sets survives any
category-preserving forcing, although the full ideal can lose
metrisability.
A \(\sigma\)-centred forcing can change the topology on
the finite sets while preserving first countability.
\end{abstract}
\maketitle

\section{The distinction between an ideal and its code}
Write \(\Fin=[\omega]^{<\omega}\). Ideals on \(\omega\) contain \(\Fin\)
and are proper unless otherwise specified. Write \(a\subseteq^* b\) if
\(a\setminus b\) is finite. A \emph{pseudo-union} of a family is an upper
bound under \(\subseteq^*\) in the given ideal. An ideal is a P-ideal if
every countable subfamily has a pseudo-union. Call it \emph{principal
modulo finite} if the whole ideal has one.

The bounded topology \(\tau_I\) of Hernández-Hernández, Hrušák and
Rivas-González \cite{HHR} is defined by the following closed-set test.
A set \(C\subseteq I\) is closed if and only if \(C\cap\Pow(b)\) is
product closed in \(2^b\) for each \(b\in I\). Write
\[
 X_I=(\Fin,\tau_I\res\Fin),\qquad
 \chi_f(I)=\chi(\varnothing,X_I).
\]
We count the least size of a neighbourhood base, allowing the value
one at an isolated point. For an extension \(V\subseteq W\) and
\(I\in V\) let
\[
 \gen I W=\{x\subseteq\omega:x\in W,\ (\exists b\in I)\ x\subseteq b\}.
\]
Each generator \(b\) is old. The subsets of \(b\) and the closed-set
test are computed in \(W\). Reinterpreting a Borel definition of \(I\)
can give a different ideal.

\begin{main}\label{thm:main}
Let \(V_1\) be obtained from \(V\) by one full Brendle order \(\Q(\A)\)
as in Section~\ref{sec:force}, or by standard Hechler forcing. Let \(W\)
be any further extension by a finite support iteration of
\(\sigma\)-linked orders, possibly of length zero. For every ideal
\(I\in V\), put \(J=\gen I W\). The following are equivalent.
\begin{samepage}
\begin{enumerate}
\item \(I\) is principal modulo finite in \(V\).
\item \((J,\tau_J)\) is metrisable in \(W\).
\item \(X_J\) is first countable in \(W\).
\end{enumerate}
\end{samepage}
In the open-point game on \(X_J\), player I wins in case (1).
Player II wins exactly when \(I\) fails to be a P-ideal in \(V\).
In the remaining case neither player has a winning strategy.
\end{main}

\begin{criterion}\label{thm:bounds}
Under the same assumptions, if \(I\) is a P-ideal then
\(\chi_f(J)\geq\chi_f(I)^V\). For \(I\) without a largest member modulo
finite the following lower bounds hold, with the hypotheses on the
left evaluated in \(V\).
\[
\begin{array}{ll}
 I\ \text{an analytic P-ideal} & \chi_f(J)\geq \dd^V,\\
 I\ \text{a P-ideal with some }a\notin I,\ I\res a\ \text{nonmeagre}
      & \chi_f(J)\geq\dd^V,\\
 I\ \text{not a P-ideal} & \chi_f(J)\geq\bb^W .
\end{array}
\]
In particular if \(X_I\) is first countable in \(V\) and \(I\) is a
P-ideal without a largest member modulo finite, then
\(\chi_f(J)\geq\dd^V\).
\end{criterion}

As usual, \(\bb,\dd\) are the bounding and dominating numbers for
eventual domination \(\leq^*\) on \(\om\). For a single step the continuum stays \(\cc^V\) by counting nice names
in a ccc order of size at most \(\cc^V\). Thus, for example, the
analytic bound is exact when \(\dd=\cc\) in \(V\).

Guzmán, Hrušák, Landeros and Sáenz \cite{GHLS} study the completion
\[
 H(I)=\{a\subseteq\omega:I\res a \text{ is nonmeagre in }2^a\},
 \qquad I\res a=I\cap\Pow(a).
\]
Their Theorem~4.3 concerns metrisability of a P-ideal. We first
characterise the topology on the finite sets for an arbitrary ideal.
We allow \(H(I)\) and the ideal \(K\) below to be \(\Pow(\omega)\).
The Polish topology of an analytic P-ideal is given by its submeasure
metric (Section~\ref{sec:cubes}).

\begin{profile}\label{thm:zfc}
In ZFC the following are equivalent.
\begin{enumerate}
\item \(X_I\) is first countable.
\item \(H(I)\) is an analytic P-ideal.
\item There is an analytic P-ideal \(K\supseteq I\) in whose Polish
topology \(I\) is nonmeagre.
\end{enumerate}
When these conditions hold, \(H(I)\) is the unique witness to (3)
and the least analytic ideal containing \(I\). The full space
\((I,\tau_I)\) is metrisable exactly when (1) holds and \(I\) is
a P-ideal. For a P-ideal \(I\), analyticity of \(H(I)\) suffices
in (2) and is equivalent to \(H(I)\) being \(F_{\sigma\delta}\).
\end{profile}

Boaz Tsaban independently obtained the P-ideal case of Theorem C
(personal communication).
Condition~(3) extends his nonmeagreness criterion to \(X_I\) without
the P-ideal hypothesis. We use Solecki's representation theorem
\cite{Solecki} and the completion approach of \cite[Section~4]{GHLS}.

For proper forcing preserving category, metrisability of \(I\) passes
to \(J=\gen I W\) by \cite[Proposition~4.9]{GHLS}. On \(\Fin\) the
metric survives without properness or the P-property
(Proposition~\ref{prop:cohen}). For a metrisable \(I\) with
\(\add^*(I)<\add(\M)\), the least size of a forcing that can destroy
full metrisability is \(\add^*(I)\), even if we require category
preservation (Proposition~\ref{prop:collapse}).
Proposition~\ref{prop:changed-metric} gives a \(\sigma\)-centred
forcing for which \(X_J\) remains first countable with a strictly
finer topology on \(\Fin\).

The lower bounds in Theorem B come from the order \(\D(V,V_1)\) of
functions dominating the ground model under eventual domination.
Its coinitiality is \(\dd^V\) for the two forcings of Theorem A.
For standard Laver forcing the answer involves the cofinality of an
old ordinal in a new model. Write \(\ttt\) for the tower number and
\(\hh,\hw\) for the distributivity numbers of the positive part of
\(\Pow(\omega)/\Fin\) and its countable full-support power, respectively.
We recall the relevant inequalities in Section~\ref{sec:laver}.

\begin{lavertest}\label{thm:laver}
Let \(M=V[\ell]\) be an extension by one standard Laver real. All
cardinals up to and including \(\hw^V\) are preserved, and
\[
 \ttt^V\leq\hw^V\leq
 \coin(\D(V,M),\leq^*)=\cf^M(\bb^V)
 \leq\cc^M=|\hh^V|^M\leq\hh^V\leq\bb^V\leq\dd^V.
\]
The map \(f\mapsto y_f\) of \eqref{eq:laver-map} takes old strictly
increasing functions to \(\D(V,M)\) and reverses \(\leq^*\).
For every family \(\mathcal F\in V\) of such functions,
\[
 \{y_f:f\in\mathcal F\}\text{ is coinitial in }\D(V,M)
 \quad\Longleftrightarrow\quad
 \mathcal F\text{ is unbounded in }V.
\]
There is a family in \(M\) of old strictly increasing functions
escaping every old bound whose image is a singleton.

Let \(W\) be any further extension of \(M\) by a finite support
iteration of \(\sigma\)-linked orders, including the trivial iteration.
For every ideal \(I\in V\), the equivalences and game conclusions of
Theorem A hold for \(J=\gen I W\). For every P-ideal \(I\in V\),
\[
 \chi_f(J)^W\geq \min\{\chi_f(I)^V,\hw^V\}.
\]
If in addition \(I\) has no largest member modulo finite and either
\(I\) is analytic or \(H(I)\ne I\) in \(V\), then
\(\chi_f(J)^W\geq\cf^M(\bb^V)\). This includes every such P-ideal
with \(X_I\) first countable in \(V\).
\end{lavertest}

Unboundedness in \(V\) means that for every old \(h\in\om\)
some \(f\in\mathcal F\) satisfies \(f\not\leq^*h\). In \(M\) the
real \(\ell\) bounds all the old functions. Two questions about the
image must also be distinguished. A family can have no common lower
bound in the cut and still miss a target, even at the minimum size
\(\cf^M(\bb^V)\) of a family with no common lower bound
(Proposition~\ref{prop:laver-fibres}). Proposition~\ref{prop:laver-pairs}
characterises which pairs of old functions give coinitial families
by composition with a fixed dominating real.

The cofinality of the old ordinal \(\bb^V\) is computed in \(M\).
If \(\hh^V<\dd^V\), both the coinitiality of the cut and the character
on finite sets for the generated summable ideal in \(M\) are strictly
below the ordinal \(\dd^V\). Its cardinality in \(M\) is \(\cc^M\),
so this does not imply strict inequality with \(|\dd^V|^M\).
If \(\hw^V=\hh^V\), the cut has coinitiality \(\hw^V=\cc^M\).

Section~\ref{sec:laver} also treats extensions satisfying
\(|\dd^V|^W<\bb^W\) and explains an obstruction to the Laver argument
for the forcing \(\Q_1\) of Fernandes and Mezabarba \cite{FM}.

\section{Cubes, blocks and the completion}\label{sec:cubes}
In this section restrictions, \(H(I)\) and exhaustion families may
be the whole power set of their domain. Each cube \(\Pow(b)\) has the product
topology, since the ideal topology refines the product topology and
the cube inclusion is continuous. Translation by symmetric difference
with \(a\in I\) is a homeomorphism. Indeed it takes the cube on \(b\)
continuously into the cube on \(a\cup b\). The same test gives a
continuous inclusion and retraction for \(I\res y\), the latter by
intersection with \(y\). In particular \(X_{I\res y}\) has the subspace
topology on \(\ft y\).

\begin{lemma}\label{lem:seq}
A sequence \(x_n\in I\) tends to \(\varnothing\) in \(\tau_I\) if and only
if it tends to \(\varnothing\) pointwise and every subsequence has a
further infinite subsequence lying in one cube \(\Pow(b)\), \(b\in I\).
Taking termwise subsets and taking symmetric differences of two null
sequences preserve convergence to \(\varnothing\).
\end{lemma}
\begin{proof}
A subsequence with no such refinement meets each cube in only
finitely many terms. After removing empty terms its range is closed
and misses \(\varnothing\). Conversely, a subsequence outside a
neighbourhood cannot have a pointwise null refinement inside a cube.
For two sequences thin twice and take the union of the two bounds.
\end{proof}

We use the Jalali-Naini--Talagrand partition criterion
\cite[Section 2]{GHLS}. Equivalently,
\begin{equation}\label{eq:blocks}
\begin{split}
 a\in H(I)\ \Longleftrightarrow\ &
 \text{every disjoint sequence of nonempty finite subsets}\\
 &\text{of \(a\) has an infinite subunion in \(I\)}.
\end{split}
\end{equation}
Indeed, for any such sequence the sets containing infinitely many
whole blocks form a comeagre set. In the other direction a partition
witnessing meagreness violates the stated condition. Finite \(a\)
satisfy it vacuously. Thinning twice proves that \(H(I)\) is an ideal,
allowing the improper case. Empty intersections with either piece of a
union can simply be retained if they occur infinitely often. By
Lemma~\ref{lem:seq}, \eqref{eq:blocks} says that every such block
sequence converges in \(X_I\).

For \(U\subseteq\Fin\) put
\[
 D_U=\{a\subseteq\omega:(\exists k)\ \ft{a\setminus k}\subseteq U\}.
\]
Here \(k=\{0,\ldots,k-1\}\). The set \(D_U\) is \(F_\sigma\).
If \(\mathcal B\) is a local base in \(X_I\) at the empty set then
\begin{equation}\label{eq:base}
                         H(I)=\bigcap_{U\in\mathcal B}D_U .
\end{equation}
Failure of a tail condition gives disjoint blocks outside \(U\)
by recursion. Conversely the tail conditions force every disjoint
block sequence to converge.

\begin{lemma}\label{lem:tail}
If \(I\) is a P-ideal then \((I,\tau_I)\) is Fréchet--Urysohn, and
\(U\subseteq\Fin\) is a neighbourhood of \(\varnothing\) in \(X_I\)
exactly when \(I\subseteq D_U\). For every ideal the forward
implication holds. First countability of the full ideal implies that
\(I\) is a P-ideal.
\end{lemma}
\begin{proof}
For \(E\subseteq I\) let \(C\) be the union over \(b\in I\) of the
product closures of \(E\cap\Pow(b)\) in \(\Pow(b)\).
If \(y_n\in C\cap\Pow(a)\) tends pointwise to \(y\), take witnessing
cubes \(b_n\) for the \(y_n\). Enlarge a pseudo-union \(b\) of the
\(b_n\) to contain \(a\). Choose \(x_n\in E\cap\Pow(b_n)\) agreeing
with \(y_n\) on \(n\cup(b_n\setminus b)\). Then \(x_n\subseteq b\) and
\(x_n\to y\) pointwise. Thus \(C\) is closed by the cube test, and
every point in the closure of \(E\) is a limit from \(E\) inside one
cube. Apply this to \(E=\Fin\setminus U\) to obtain sufficiency of
the tail condition. Necessity follows by restriction to each cube.

If the full ideal has a decreasing countable local base at
\(\varnothing\), take an increasing sequence \(a_n\in I\) and choose
\(k_n\) with \(a_n\setminus k_n\) in the \(n\)-th basic neighbourhood.
A cube containing a subsequence supplies a pseudo-union. Finite
unions reduce any countable family to the increasing case.
\end{proof}

A lower semicontinuous submeasure \(\phi\) vanishes at the empty set,
is monotone and subadditive, is finite on finite sets, and satisfies
\(\phi(a)=\sup\{\phi(F):F\in\ft a\}\). Set
\[
 \Exh(\phi)=\{a:\lim_m\phi(a\setminus m)=0\}.
\]
This is an \(F_{\sigma\delta}\) P-ideal. For the P-property, cut tails
of the \(n\)-th set to have value at most \(2^{-n}\) and take their
union. Lower semicontinuity bounds the union of the late tails by
the corresponding series, and the finitely many early tails are
exhaustive. We may require positive values on singletons by adding
a measure with positive summable weights.

\begin{lemma}\label{lem:metric}
The space \(X_I\) is first countable if and only if
\(H(I)=\Exh(\phi)\) for some lower semicontinuous submeasure.
For a fixed lower semicontinuous \(\phi\) positive on singletons, the metric
\(d_\phi(a,b)=\phi(a\sm b)\) induces the topology on \(X_I\) if and
only if \(H(I)=\Exh(\phi)\). In this case, if \(I\) is a P-ideal,
\(d_\phi\) also induces \(\tau_I\) on \(I\).
\end{lemma}
\begin{proof}
By Lemma~\ref{lem:seq} and translations, symmetric difference is
sequentially continuous. If \(X_I\) is first countable, this gives continuity on
\(X_I\times X_I\). Choose a bounded invariant compatible metric \(d\)
on the resulting Hausdorff group by Birkhoff--Kakutani, and put
\[
             \phi(a)=\sup_{F\in\ft a} d(\varnothing,F).
\]
Splitting a finite subset of \(a\cup b\) into disjoint pieces in \(a,b\)
proves subadditivity. The other axioms are immediate. The metrics
\(d,d_\phi\) have the same null sequences on \(\Fin\). For the less
immediate direction take maximising subsets and use
Lemma~\ref{lem:seq}. By \eqref{eq:blocks}, \(a\in H(I)\) exactly when
every disjoint sequence of finite subsets of \(a\) is \(\phi\)-null.
This is equivalent to \(a\in\Exh(\phi)\), since a positive lower bound
on tails yields successive finite blocks of uniformly positive value.

Conversely suppose \(I\subseteq H(I)=\Exh(\phi)\), adding a positive
summable measure if necessary. The metric is finite on
\(I\), and its restriction to every cube is product continuous by
exhaustion. Thus it induces a coarser topology. Consider a
\(d_\phi\)-null sequence of finite sets, and start with any subsequence.
Thin to have summable values. The union belongs to \(\Exh(\phi)\)
by the series argument above. Positive singleton values give
pointwise convergence, so thin further to disjoint terms. If infinitely
many terms are empty we are done. Otherwise \eqref{eq:blocks} supplies
a subsequence bounded in \(I\). Lemma~\ref{lem:seq} gives the desired
convergence. For arbitrary terms in a P-ideal, subtract a pseudo-union.
The finite remainders converge by what we just proved, and the
intersections with the pseudo-union converge inside its cube. Apply
Lemma~\ref{lem:seq} again. Translations and first countability of the
metric domain now give continuity of the inverse identity maps.
\end{proof}

\begin{lemma}\label{lem:analytic}
If \(I\) is a P-ideal and \(H(I)\) is analytic, then \(H(I)\) is a P-ideal.
\end{lemma}
\begin{proof}
Disjointify a sequence in \(H(I)\) by subtracting all earlier terms.
A pseudo-union of the resulting \(a_n\) works for the original sequence
since each original term lies in a finite union of the pieces. Put
\(a=\bigcup_n a_n\). The ideal on \(a\)
\[
 K=\{x\subseteq a:(\forall n)\ x\cap a_n\in I\}
\]
is nonmeagre. Given disjoint finite blocks in \(a\), thin the indices
successively for each \(n\) so the union of the intersections with
\(a_n\) belongs to \(I\), using \eqref{eq:blocks}. An increasing diagonal
selection adds just finitely many exceptions in each row. Apply
\eqref{eq:blocks} on \(a\). Now
\[
 L=\{x\subseteq a:(\exists b\in H(I))(\forall n)\
                            x\cap a_n\subseteq^* b\}
\]
is an analytic ideal containing \(K\), by the P-property of \(I\).
An ideal containing the finite sets with the Baire property is meagre
or the whole cube. Indeed if nonmeagre it is comeagre on a cylinder,
hence comeagre by finite changes, and contains a complementary pair.
Thus \(a\in L\), as desired.
\end{proof}

Every analytic ideal \(B\) containing \(I\) contains \(H(I)\).
Indeed, if \(a\notin B\), the preceding Baire property argument
makes the proper analytic ideal \(B\res a\) meagre in \(2^a\).
In particular, \(H(I)=I\) whenever \(I\) is analytic.

\subsection{Nonmeagreness in the completion}\label{sec:nonmeagre}
Let \(K=\Exh(\phi)\), with \(\phi\) lower semicontinuous and positive
on singletons. The metric \(d_\phi\) on \(K\) is complete. A Cauchy
sequence \((a_j)\) has a pointwise limit \(a\) by positivity on
singletons. If \(d_\phi(a_i,a_j)<\varepsilon\) for \(i,j\ge m\),
lower semicontinuity gives \(\phi(a_i\sm a)\le\varepsilon\)
for \(i\ge m\). Thus \(\phi(a\setminus n)\le\varepsilon+
\phi(a_m\setminus n)\), proving exhaustion and convergence.
The finite sets are dense by exhaustion. Since \(H(K)=K\),
Lemma~\ref{lem:metric} identifies this Polish topology with \(\tau_K\).

We adapt Tsaban's nonmeagreness argument to a space of codes that
we can use again in a forcing extension. Where his block construction
avoids finitely many translates, we choose a single word that works
after each of finitely many prefixes.

For each \(n\), fix a surjection
\[
 e_n:\omega\longrightarrow
 \{F\in\ft{\omega\setminus n}:\phi(F)<2^{-n}\},
 \qquad e_n(0)=\varnothing .
\]
For \(x\in\om\) set \(u(x)=\bigcup_n e_n(x(n))\), and for \(I\subseteq K\)
put \(S_I=\{x\in\om:u(x)\in I\}\). The geometric bound gives
\(u(x)\in K\). Agreement below \(m\) bounds the distance between
two images by \(\sum_{n\ge m}2^{-n}\), so \(u\) is continuous.

\begin{lemma}\label{lem:codes}
For any ideal \(I\subseteq K\), the following are equivalent.
\begin{enumerate}
\item \(H(I)=K\).
\item \(S_I\) is nonmeagre in \(\om\).
\item \(I\) is nonmeagre in \((K,d_\phi)\).
\end{enumerate}
\end{lemma}
\begin{proof}
Assume (1). Given decreasing dense open sets \(D_j\) in \(\om\),
we shall meet them all with one code in \(S_I\).
Starting at \(l_0=0\), choose a word \(q_j\) on each interval
\([l_j,l_{j+1})\). On each earlier interval allow either the word
already chosen or the zero word. For each of the resulting prefixes
\(s\), at most \(2^j\) in all, require
\([s\cat q_j]\subseteq D_j\), where brackets denote a cylinder.
To do this, handle the prefixes in turn, lengthening the common word
by density and openness. Each lengthening preserves the inclusions
already obtained.

Pad \(q_j\) with zeros so that the interval is nonempty and its right
endpoint exceeds every integer in
\[
 E_j=\bigcup_{l_j\le n<l_{j+1}}e_n(q_j(n)),
\]
where the coordinates of \(q_j\) are indexed by the interval.
Then \(E_j\subseteq[l_j,l_{j+1})\), and the union of all \(E_j\)
is in \(K=H(I)\) since the concatenation codes it.
By \eqref{eq:blocks} there is an infinite \(L\subseteq\omega\) with
\(\bigcup_{j\in L}E_j\in I\). If infinitely many blocks are empty,
use those indices. Use \(q_j\) on \(L\) and zeros elsewhere.
This code belongs to \(S_I\) and meets \(D_j\) for every \(j\in L\),
hence meets them all.

For (2) to (3), the closure of \(u([s])\) contains a neighbourhood
of \(a=\bigcup_{n<m} e_n(s(n))\) for every cylinder \([s]\) of
length \(m\).
Indeed, choose a radius less than \(2^{-m}\) and less than every
singleton value on \(a\cup m\). Every finite \(b\) in this ball
contains \(a\), agrees with \(a\) below \(m\), and has
\(\phi(b\setminus a)<2^{-m}\). Code \(b\setminus a\) at coordinate
\(m\) and use zeros afterwards. The finite sets are dense in the ball.
Consequently no closed nowhere dense set can contain the image of a
cylinder. By continuity its preimage is closed nowhere dense.
If \(I\) were meagre, so would be \(S_I\).

Finally assume (3). For every \(a\in K\) the projection
\(p_a:K\to 2^a\), \(x\mapsto x\cap a\), is continuous and open.
The cube has its product topology, and each ball maps onto the
ball of the same radius about the image of its centre, since one can
change just the coordinates in \(a\). Thus \(p_a[I]=I\res a\)
is nonmeagre, as preimages of meagre sets are meagre.
This gives \(K\subseteq H(I)\). Analyticity of \(K\) gives the
opposite inclusion.
\end{proof}

\begin{proof}[Proof of Theorem C]
By Solecki's theorem \cite{Solecki} every analytic P-ideal is of the
form \(\Exh(\phi)\). For the whole power set use positive summable
weights. Lemma~\ref{lem:metric} gives (1) if and only if (2).
Lemma~\ref{lem:codes} gives (2) if and only if (3) and identifies
every witness with \(H(I)\), which lies in every analytic ideal
containing \(I\). Lemmas~\ref{lem:tail}--\ref{lem:analytic} give
the assertions about the full space.
\end{proof}

\section{The game on finite sets}\label{sec:game}
In inning \(n\) of the open-point game of Gruenhage \cite{Gruenhage},
player I chooses a neighbourhood \(U_n\) of \(\varnothing\) in \(X_I\),
and player II chooses \(F_n\in U_n\). Player I wins if and only if
\(F_n\to\varnothing\). This is the game as stated in
\cite[pp.~10--11]{GHLS}.

\begin{proposition}\label{prop:game}
Player I has a winning strategy exactly when \(X_I\) is first countable.
If \(H(I)\) is a P-ideal, or if \(I\) is a P-ideal, player II has no
winning strategy.
\end{proposition}
\begin{proof}
A decreasing base wins for I. Conversely a strategy for I uses only
countably many neighbourhoods, since the opponent has countably many
possible replies. If these fail to form a base, II can reply outside a
fixed neighbourhood at every inning. This is \cite[Lemma 4.4]{GHLS}.

First suppose \(I\) is a P-ideal. Given a strategy for II, at each
retained history the possible replies meet every neighbourhood.
If the empty reply is possible, keep it with one witnessing move.
Otherwise use Lemma~\ref{lem:tail} to retain a sequence of possible
replies tending to zero inside one cube, with a witnessing move for
each. This gives a countably branching tree. Take \(b\in I\) bounding
its countably many cubes modulo finite. At round \(n\) follow a retained
reply contained in \(b\setminus n\). Only finitely many points of the
current cube generator have to be avoided, so this is possible.
The replies converge inside \(\Pow(b)\), defeating the strategy.

For the assertion about \(H(I)\), the inclusion \(I\to H(I)\) is
continuous by the cube test. The two topologies on \(\Fin\) have
identical convergent sequences. Indeed, from a null sequence for
\(H(I)\), refine any subsequence to one bounded in \(H(I)\), then thin
to disjoint finite sets and use \eqref{eq:blocks}. Apply
Lemma~\ref{lem:seq}. When \(H(I)\) is a P-ideal, \(X_{H(I)}\) is
Fréchet--Urysohn by Lemma~\ref{lem:tail}, so the inverse identity
is continuous as well. Apply the preceding argument to \(H(I)\).
\end{proof}

\begin{proposition}\label{prop:nonP}
Suppose \(a_n\in H(I)\) are increasing, \(a=\bigcup_n a_n\), and
\[
 L=\{x\subseteq a:(\exists b\in H(I))(\forall n)\
                                  x\cap a_n\subseteq^* b\}
\]
is meagre in \(2^a\). Then II has a winning strategy and
\(\chi_f(I)\geq\bb\). In particular if \(H(I)\) is analytic, the game is
determined. Under this analyticity hypothesis, I wins if \(H(I)\) is
a P-ideal and II wins otherwise.
\end{proposition}
\begin{proof}
Take a partition of \(a\) into finite blocks \(P_k\) with no infinite
subunion in \(L\). In inning \(n\), II chooses \(P_{k_n}\cap a_n\)
with \(k_n\) strictly increasing and sufficiently large to be a legal
reply. This is possible by \eqref{eq:base}. If infinitely many replies
lie inside \(b\in I\), the union of the corresponding \emph{whole}
blocks belongs to \(L\), witnessed by \(b\). Indeed for each fixed
\(j\), the intersection with \(a_j\) was retained once \(n\geq j\).
This contradicts the partition property. Apply Lemma~\ref{lem:seq}.

For each basic neighbourhood \(U\) let \(f_U(n)\) be a cutoff above
which \(P_k\cap a_n\in U\). A base of size less than \(\bb\) would
give a strictly increasing sequence \(k_n\) eventually above each
\(f_U(n)\), making the replies converge, the same contradiction.
If \(H(I)\) is analytic and fails the P-property, take increasing
\(a_n\) without a pseudo-union in \(H(I)\). The displayed \(L\) is then
a proper analytic ideal and hence meagre. For the other case use
Theorem C and Proposition~\ref{prop:game}.
\end{proof}

\begin{corollary}\label{cor:analytic}
For analytic \(I\), player II wins exactly when \(I\) fails to be a
P-ideal.
\end{corollary}
\begin{proof}
Here \(H(I)=I\). Apply Proposition~\ref{prop:nonP}.
\end{proof}

\subsection{The unrestricted converse}
The converse in \cite[Lemma 4.5]{GHLS} asserts that every non-P-ideal
gives a win to II. The proof asserts that the finite subspace of every such ideal fails
to be Fréchet at the empty set. The following example disproves that
assertion.

\begin{proposition}\label{prop:square}
In ZFC there is a non-P-ideal for which I wins on the finite sets.
\end{proposition}
\begin{proof}
Take a free ultrafilter \(\mathcal U\) on \(\omega\) and on
\(\omega\times\omega\) let
\[
 \mathcal F=\{x:\{n:x_n\in\mathcal U\}\in\mathcal U\},
 \qquad x_n=\{m:(n,m)\in x\}.
\]
Let \(I\) be its dual ideal, identifying the countable domain with
\(\omega\). Each row belongs to \(I\), but a pseudo-union would have
cofinite sections on every row and hence belong to \(\mathcal F\).
The ideal is nonmeagre, since it and its homeomorphic image under
pointwise complementation cover the cube. Thus \(H(I)=\Pow(\omega)\).
Every neighbourhood in \(X_I\) contains all finite sets on some tail,
by \eqref{eq:base}. Player I can play the product neighbourhoods
\(\ft{\omega\setminus n}\) and win.
\end{proof}

One can keep \(H(I)\) proper by taking the direct sum of this ideal
with \(\Fin\) on a second copy of \(\omega\). Formula~\eqref{eq:blocks}
gives \(H(I\oplus\Fin)=\Pow(\omega)\oplus\Fin\), an analytic P-ideal.
These examples also show why the P-assumption matters in assertion
(2) of the abstract of \cite{GHLS}. In the first example a positive
summable measure exhausts the whole cube, while the full ideal is
not first countable. Theorem~4.3 in the body of that paper explicitly
assumes a P-ideal. The counterexample does not apply to that theorem.

\section{What a dominating real does to old sets}\label{sec:dom}
For now let \(V\subseteq W\) be any transitive extension of ZFC models
(in particular any forcing extension), \(I\in V\),
\(J=\gen I W\). A failure of the P-property persists, since a putative
pseudo-union of an old sequence lies in an old generator. If \(W\) is a
ccc forcing extension of \(V\), the P-property also persists. For each member of a named
sequence take a name for an old generator covering it. The possible
generators for each name form a countable set by the countable chain
condition. Bound their union as a family modulo finite in \(V\).
We will also use the same argument for a family of \(\nu\) old objects,
obtaining a ground cover of size at most \(\max(\nu,\aleph_0)\).

Assume that \(W\) contains \(d\in\om\) eventually dominating every
function in \(V\). We may increase \(d\) to have \(d(k)\geq k\).
For an infinite old set \(z\), the intervals \([k,d(k)]\) eventually
meet \(z\), by applying domination to \(k\mapsto\min(z\setminus k)\).

\begin{lemma}\label{lem:old}
In \(W\) we have \(H(J)\cap V=I\). If \(I\) fails the P-property then
player II wins on \(X_J\) and \(\chi_f(J)\geq\bb^W\).
\end{lemma}
\begin{proof}
For \(y\in V\setminus I\), \(y\subseteq\omega\), every old \(b\in I\)
misses infinitely many points of \(y\). Set \(k_0=0\) and
\(k_{n+1}=d(k_n)+1\). The disjoint blocks \(y\cap[k_n,k_{n+1})\)
eventually escape containment in each such \(b\), and hence in each
member of \(J\). Discard the finitely many empty blocks and apply
\eqref{eq:blocks}. The reverse inclusion is immediate.

Take increasing \(a_n\in I\) with no pseudo-union in \(I\). In inning
\(n\), after \(U\) is played choose \(k\geq n\) with
\(\ft{a_n\setminus k}\subseteq U\), and reply with
\(a_n\cap[k,d(k)]\). For each old \(b\in I\) there is an \(i\) with
\(a_i\setminus b\) infinite. All sufficiently late replies therefore
escape \(b\), whatever the choices of \(k\). This defeats convergence
by Lemma~\ref{lem:seq}. If a base had size less than \(\bb^W\), take
one function eventually bounding its cutoff functions
\(n\mapsto\min\{k\geq n:\ft{a_n\setminus k}\subseteq U\}\). Using
its values, increased to at least \(n\), would give a convergent
sequence with the same escape property.
\end{proof}

Write
\[
 \D(V,W)=\{x\in(\om)^W:(\forall f\in(\om)^V)\ f\leq^*x\}.
\]
Its coinitiality is the least size of a family \(\mathcal E\) in this
set such that every member eventually dominates a member of
\(\mathcal E\). The following bound reduces a topological question to
an order-theoretic one.

\begin{proposition}\label{prop:array}
If \(I\) is an analytic P-ideal without a largest member modulo finite
and \(\D(V,W)\ne\varnothing\), then
\[
                  \chi_f(J)\ \geq\ \coin(\D(V,W),\leq^*).
\]
\end{proposition}
\begin{proof}
In \(V\), represent \(I=\Exh(\phi)\) by Solecki's theorem. For every \(n\)
let \(B_n=\{i:\phi(\{i\})\leq 2^{-n}\}\). Every member of \(I\) is
almost contained in \(B_n\), so \(B_n\notin I\). Choose
\(0<\epsilon_n\leq 2^{-n}\) strictly below the tail limit of \(B_n\).
For \(n,m\in\omega\) take a finite set
\[
 F_{n,m}\subseteq B_n\setminus\max(n,m),\qquad
 \epsilon_n\leq \phi(F_{n,m})\leq 2^{1-n}.
\]
Use the shortest initial segment of this tail reaching
\(\epsilon_n\). The final point adds at most \(2^{-n}\).
The array has two properties in \(V\).
\begin{enumerate}
\item For each \(b\in I\), the set \(\{m:F_{n,m}\subseteq b\}\)
is finite for each \(n\), by exhaustion.
\item For every \(f\in\om\), the union of the \(F_{n,f(n)}\) belongs
to \(I\), by the summable upper bounds.
\end{enumerate}
Work in \(W\) and fix \(d\in\D(V,W)\). For a neighbourhood \(U\)
of the empty set in \(X_J\), define
\[
 g_U(n)=\max\big(\{0\}\cup\{m\leq d(n):F_{n,m}\in U\}\big).
\]
For every old \(f\), the sequence \(F_{n,f(n)}\) tends to zero inside
an old cube by (2), and \(f\leq^* d\). Thus \(g_U\in\D(V,W)\).

For any \(e\in\D(V,W)\) the family
\(E_e=\{F_{n,m}:m\geq e(n)\}\) meets each old cube in finitely many
sets. Indeed, for each old generator \(b\), \(e\) eventually dominates
the old function giving one more than the row maximum in (1), using
zero for empty rows. Only finitely many rows can contribute, each
finitely. Hence \(E_e\) is closed in \(J\) and omits the empty set.
For any basic \(U\) avoiding \(E_e\), \(g_U\leq e\). The functions
from a base are therefore coinitial.
\end{proof}

The same array in \(V\) sends an inclusion-cofinal family of generators
to a dominating family by row maxima. This recovers the relevant
lower bound \(\cof(I,\subseteq)\geq\dd\) from the cofinal type of
nonprincipal analytic P-ideals, cf.\ \cite[Theorem 6]{TodorGaps}.

\section{Passing through an iteration}\label{sec:transfer}
Here is a way to handle new names for local bases, including at limits
of countable cofinality. A family of conditions is \emph{linked} if
any two are compatible. An order is \(\sigma\)-linked if it is a
countable union of linked families.

\begin{lemma}\label{lem:small}
Let \(P\) be a finite support iteration of \(\sigma\)-linked orders,
with no restriction on its length. In the initial model there is a
dense collection of conditions such that any subcollection of size
at most \(\cc\) is a countable union of linked families.
\end{lemma}
\begin{proof}
Fix names for the countable linked covers at all coordinates. Use
conditions for which the earlier part decides at each support
coordinate a natural number naming a linked piece containing that
coordinate's value. These are dense by induction. At the largest
support coordinate first strengthen the prefix to decide such a
number, then strengthen that prefix to one of the prescribed form by
induction and restore the last coordinate. Allow explicit trivial
coordinates. The empty condition needs no decision.

Label each such condition by one finite partial map from the length
to \(\omega\) witnessing its decisions. If two labels agree on their
common domain, the conditions are compatible. Work up their combined
finite support. At a shared coordinate the common prefix forces both
values to lie in the same linked piece, so choose a name for a
common extension there. At an unshared coordinate keep the single
requirement.

For a subcollection of size at most \(\cc\) inject the union of its
supports into \(2^\omega\). There are countably many total labellings
given by a length \(n\) and a map \(2^n\to\omega\) applied to the
initial segments of the assigned reals. Each finite label extends to
one of these by separating its finitely many arguments. Conditions
extending in this way to the same total labelling are linked.
\end{proof}

\begin{theorem}\label{thm:transfer}
Let \(K\) be any P-ideal in \(M\), \(P\) as in Lemma~\ref{lem:small}
in \(M\), and \(N=M[G]\) a \(P\)-extension. Then
\[
                 \chi_f(\gen K N)^N\ \geq\ \chi_f(K)^M .
\]
\end{theorem}
\begin{proof}
\emph{Extracting a ground-model base.}
Keep the P-ideal \(K\) fixed. For this argument \(P\) can be any
forcing in \(M\). Fix an infinite cardinal \(\nu\) of \(M\). Suppose \(p\) forces
that the sets \((\dot U_i)_{i<\nu}\) refine every old neighbourhood
of zero in \(X_K\) and that for each \(i\) and each \(a\in K\)
some \(k\) satisfies \(\ft{a\setminus k}\subseteq\dot U_i\).
Here refinement means that each old neighbourhood contains at
least one \(\dot U_i\).

Suppose there are families \(C_j\), \(j<\omega\), of conditions below
\(p\) in \(M\) with the following two properties.
\begin{enumerate}
\item For \(i<\nu\), \(a\in K\), \(k<\omega\) and an old neighbourhood
\(U\), if some condition below \(p\) forces
\begin{equation}\label{eq:between}
                 \ft{a\setminus k}\subseteq\dot U_i\subseteq U,
\end{equation}
then some condition in \(\bigcup_j C_j\) forces the same inclusions.
\item No two conditions in the same \(C_j\) force opposite answers
to \(F\in\dot U_i\), for any \(i<\nu\) and \(F\in\Fin\).
\end{enumerate}
We claim that \(\chi_f(K)^M\leq\nu\). In \(M\) put
\[
 V_{ij}=\{F\in\Fin:(\exists r\in C_j)\ r\forces F\in\dot U_i\}.
\]
Whenever \(V_{ij}\) is not a neighbourhood, choose
\(a_{ij}\in K\setminus D_{V_{ij}}\) by Lemma~\ref{lem:tail}.
For each \(i\) take a pseudo-union \(b_i\in K\) of these witnesses
over \(j\), using \(\varnothing\) if there are none.

Now fix an old neighbourhood \(U\). Strengthen \(p\) to choose a
refining \(i\), then a cutoff \(k\) for \(b_i\). By (1) a condition in
some \(C_j\) forces \eqref{eq:between} with \(a=b_i\). Therefore
\[
                  \ft{b_i\setminus k}\subseteq V_{ij}\subseteq U.
\]
Indeed, any witness to \(F\in V_{ij}\setminus U\) would contradict
(2). The first inclusion rules out \(a_{ij}\), since increasing
\(k\) past the finite set \(a_{ij}\setminus b_i\) would give a tail
of \(a_{ij}\) with all its finite subsets in \(V_{ij}\).
The neighbourhoods among the \(V_{ij}\) form the required base.

\emph{The iteration.}
The ccc keeps \(\gen K N\) a P-ideal and preserves cardinals.
Every old neighbourhood remains one by Lemma~\ref{lem:tail},
since each new member lies in an old generator. If \(K=\Fin\)
the conclusion is immediate. Otherwise an infinite generator
witnesses non-discreteness in both models, so any base is infinite.

Suppose \(p\) forces a local base indexed by an infinite
\(\nu<\chi_f(K)^M\), deciding the size first if necessary.
It satisfies the refinement and tail requirements above. For every
\(i,a,k,U\) for which \eqref{eq:between} can be forced below \(p\),
choose one such condition in the dense collection of
Lemma~\ref{lem:small}. There are at most \(\cc^M\) choices since
\(\Fin\) is countable and \(\nu<\chi_f(K)^M\leq\cc^M\). Cover these
conditions by countably many linked families \(C_j\). They satisfy
(1) by construction and (2) by compatibility. The criterion gives
\(\chi_f(K)^M\leq\nu\), a contradiction.
\end{proof}

Only the selected conditions need a countable linked cover. This
argument applies also when a name for a real first appears at a limit
of countable cofinality.

\section{One full step and countably many guards}\label{sec:force}
Let \(\Inc\) be the strictly increasing finite sequences of natural
numbers. Let \(\A\subseteq[\omega]^\omega\) be almost disjoint and
suppose every finite subfamily has coinfinite union. We allow
\(\A=\varnothing\). In the full Brendle forcing \(\Q(\A)\)
\cite[Section 2]{Brendle}, a condition is
\[
 (s,h,G),\quad s\in\Inc,\quad h:\Inc\to\omega,\quad
 G\in\ft\A,\qquad h(s\res i)=s(i)\quad(i<|s|).
\]
All functions \(h\) in the current model are allowed. A stronger
condition extends the stem, increases the function pointwise, enlarges
the finite guard set, and avoids \(\bigcup G\) on the new entries.
Call \(t\supseteq s\) reachable when each new \(t(i)\) avoids
\(\bigcup G\) and is at least \(h(t\res i)\). Exactly these stems
occur below the condition, by raising the function to the actual
entries on the added part of the stem. Conditions with the same stem
are compatible by taking maxima and unions. The order is
\(\sigma\)-centred. Its generic increasing sequence \(\eta\) is total
and dominates all old reals, since the bound at future \(t\) can
be raised to any prescribed old value \(f(|t|)\).

For standard Hechler forcing we use a finite stem in \(\omega^{<\omega}\)
and a function in \(\om\), extended by lengthening the stem above
the old coordinate bounds and raising the function. This also has
same-stem compatibility and adds a dominating real. Its bounds
depend only on the coordinate. For empty guards the Brendle order
uses bounds depending on the entire prefix. We keep the two cases
separate.

\subsection{Forcing at a fixed stem}
For a forcing sentence \(\psi\) write
\(\pure_G(t,\psi)\) if some condition with stem \(t\) and exactly
guards \(G\) forces \(\psi\). Write \(B_\psi\) for the set of stems of
conditions forcing \(\neg\psi\), with arbitrary guards. A condition
forces \(\psi\) exactly when no reachable stem lies in \(B_\psi\).
Indeed a reachable bad stem gives a common extension by same-stem
compatibility, and any condition failing to force \(\psi\) has an
extension forcing its negation.

\begin{lemma}\label{lem:pure}
Let \(M\prec H_\theta\) be countable for sufficiently large regular
\(\theta\), containing \(\A,\Q(\A),B_\psi\). For every finite
\(G\subseteq\A\), \(R=G\cap M\), and every stem \(t\),
\[
                      \pure_G(t,\psi)\iff\pure_R(t,\psi).
\]
\end{lemma}
\begin{proof}
Adding guards proves the right-to-left implication. For the other,
give rank zero to \(B_\psi\). At successive countable stages mark any
remaining \(u\) with infinitely many legal increasing children
\(u\cat m\), \(m\notin\bigcup R\), of strictly lower rank, assigning
the first such stage as rank. This recursion stabilises because the
set of stems is countable. The resulting partial rank function belongs
to \(M\) by definability from \(B_\psi,R\).

For an unmarked stem choose bounds at each unmarked extension of that stem,
including the stem itself, past the finitely many marked children
outside \(\bigcup R\). With guards \(R\)
these bounds prevent reaching \(B_\psi\). Thus the stem witnesses
pure forcing with \(R\).

At a marked node of positive rank the infinite set \(E\) of
lower-rank choices outside \(\bigcup R\) belongs to \(M\). It has
an infinite subset in \(M\) meeting every member of \(\A\setminus M\)
only finitely. If some member of \(\A\) meets \(E\) infinitely, choose
one in \(M\) by elementarity and intersect with it. Otherwise use
\(E\) itself. Consequently we can descend in rank past any given
numerical threshold while avoiding all of \(G\). This reaches rank
zero after finitely many steps. No condition with the original marked
stem and guards \(G\) can force \(\psi\).
\end{proof}

In applications \(M\) contains the relevant forcing relations coded
by sets and the parameters of the sentences. For example one may
include the whole map from finite or real parameters to bad-stem
sets, so \(B_\psi\in M\) whenever the parameters belong to \(M\).
The rank argument uses the same almost disjointness mechanism as
the preservation arguments of Brendle \cite{Brendle} and
Yoffe \cite{Yoffe}.

\subsection{Ground-model sequences}
A family is \(\omega\)-hitting if for each countable list of infinite
sets one member meets all of them infinitely. A forcing \emph{strongly
preserves} this property if, for each name for an infinite set, there
is a countable list of old infinite sets such that every old set
meeting all the tests infinitely is forced to meet the named set
infinitely. Countably many names can be handled by combining their
tests. We use the terminology of
\cite[Definition 3.1]{HR}, cf.\ \cite{BH,Dow}.
For Hechler the preservation is known. See
\cite[Lemma 31 and Corollary 32]{DowNotes} and
\cite[after Definition 12]{Scale}. We give the argument for both
orders to make the role of the guards explicit.

\begin{lemma}\label{lem:hit}
A full \(\Q(\A)\) step and standard Hechler forcing strongly preserve
\(\omega\)-hitting.
\end{lemma}
\begin{proof}
For Hechler use the equivalent nondecreasing-stem order
\cite[Theorem 4, with Neeman]{Palumbo}. For this part the numerical
bound depends on length alone. Let \(\dot S\) be forced infinite. Take
a countable elementary \(M\) containing the data, and use as tests
all infinite subsets of \(\omega\) in \(M\). Suppose an old \(b\)
meets every test infinitely but \(q\), with stem \(s\), forces
\(\dot S\cap b\subseteq k\). For the Brendle order, let \(G\) be its
guards and \(R=G\cap M\). Omit guards in the Hechler argument.

For \(X\subseteq\omega\) of the form \([i,\infty)\) or
\(\{\ell\}\), mark at rank zero the stems of conditions forcing
\(\ell'\in\dot S\) for some particular \(\ell'\in X\).
For the Brendle order use the closure from Lemma~\ref{lem:pure}
relative to \(R\). For Hechler, mark a stem when, for some fixed
positive length of extension, extensions of lower rank have arbitrarily
large first new entry. Use the least possible rank in each case.
These are the ranks of \cite[Section 2]{Brendle} and
\cite[Section 1]{BJS}, going back to \cite{BD}. The entire map from \(X\) to its partial
rank function belongs to \(M\) by uniform definability.

Two facts about marking are needed. For \(X=[i,\infty)\) all stems
are marked. Also any marked stem reachable from \(q\) can be extended
below \(q\) to force a hit in \(X\). For Brendle these follow by
pruning and descending exactly as in Lemma~\ref{lem:pure}.
For Hechler, descent works since a sufficiently large first entry
clears all the finitely many coordinate bounds along a nondecreasing
extension of fixed length. For pruning, an unmarked stem has only
finitely many first marked descendants at each fixed positive
distance \(l\). Indeed nonclosure bounds the first entries of the
marked extensions at distance \(l\). For the unmarked children
among these finitely many candidates proceed by induction
on \(l\). Put the bound at
coordinate \(|s'|+l-1\) above the last entries of all these first
marked descendants of the unmarked stem \(s'\), for each \(l\).
No marked node is now reachable from \(s'\), which for a tail
contradicts infinitude of \(\dot S\).

Fix \(i\geq k\). We claim that for every reachable \(t\) marked for
\([i,\infty)\), the set
\[
           E_t=\{\ell\geq i:t\text{ is marked for }\{\ell\}\}
\]
is nonempty. Use induction on its tail rank. Rank zero is immediate.
At positive rank take in \(M\) a sequence of lower-rank extensions
witnessing the marking, with first new entries strictly increasing.
For Brendle these are children. Thin them in \(M\) as in
Lemma~\ref{lem:pure} so the new entries meet each external guard
only finitely. For either order, all sufficiently late extensions in
the sequence are now reachable from \(q\). Discard an initial segment,
still obtaining a sequence \((t_j)\) in \(M\).

By induction \(E_{t_j}\ne\varnothing\), so the sequence
\(\ell_j=\min E_{t_j}\) belongs to \(M\). If its range were infinite,
some \(\ell_j\) would lie in \(b\). The second marking fact applied
to \(\{\ell_j\}\) contradicts \(q\). Thus a fixed \(\ell\) occurs
infinitely often. Those extensions witness that \(t\) is marked for
\(\{\ell\}\), since countably many countable ranks have a countable
upper bound. This proves the claim.

Apply the claim at \(s\) for every \(i\geq k\). Infinitely many
\(\ell\geq k\) mark \(s\) for \(\{\ell\}\). This set belongs to \(M\),
so again a hit in \(b\) contradicts \(q\).
\end{proof}

An ideal is \emph{tall} if each infinite set has an infinite subset
in the ideal. A tall P-ideal is \(\omega\)-hitting. Choose an infinite
subset in the ideal for each test, then take a pseudo-union.
Thus by Lemma~\ref{lem:hit} every old tall P-ideal generates
a tall ideal after either step. The next observation explains its relevance to the topology.

\begin{proposition}\label{prop:null}
For any forcing extension \(V\subseteq W\) the following are
equivalent.
\begin{enumerate}
\item Every old tall P-ideal generates a tall ideal in \(W\).
\item For every old P-ideal \(I\), all old null sequences of finite
sets in \(X_I\) remain null in \(X_{\gen I W}\).
\item For every old P-ideal, all old convergent sequences in the
full bounded topology retain their limits in the generated ideal.
\end{enumerate}
\end{proposition}
\begin{proof}
For (1) to (2) take an old null sequence \(F_n\) of finite sets.
In \(V\) put
\[
       K=\{z\subseteq\omega:\bigcup_{n\in z}F_n\in I\}.
\]
By Lemma~\ref{lem:seq} it is tall. It is a P-ideal. Indeed for
\(z_j\in K\) let \(a\in I\) be a pseudo-union of the corresponding
unions. Then \(\{n:F_n\subseteq a\}\) belongs to \(K\) and almost
contains each \(z_j\), by pointwise convergence. If \(K\) is improper
the sequence is already inside one old cube. Otherwise every new
infinite set of indices meets an old \(z\in K\) infinitely by (1).
This gives (2) by Lemma~\ref{lem:seq} in \(W\).

For (2) to (3) translate to zero and take an old pseudo-union of
the sequence. Its finite remainders are null by Lemma~\ref{lem:seq}
and stay null. Its intersections with the pseudo-union converge
inside an old cube. Combine the two sequences. Finally, the singleton
sequence \(\{n\}\) is null precisely for tall ideals, proving (3)
implies (1).
\end{proof}

Thus the conclusion holds also through finite support iterations
of the two orders by the strong preservation iteration lemma
\cite[Lemma 5]{BH}, \cite[Lemma 3.2]{HR}. The arbitrary
\(\sigma\)-linked tail of Theorem A is used only for the character
argument. Indeed, even a \(\sigma\)-centred order can destroy this
sequence property. For a tall P-ideal \(I\), use conditions
\((s,b)\in\Fin\times I\), end-extending \(s\) outside \(b\) and
enlarging \(b\). Equal stems are centred. The generic union is
infinite and almost disjoint from every old \(b\in I\), so the
singleton sequence ceases to converge.

\begin{corollary}\label{cor:cat}
If \(a\in H(I)\setminus I\) in \(V\) and \(I\) is a P-ideal, then
\(\chi_f(\gen I {V_1})\geq\coin(\D(V,V_1),\leq^*)\) after either step.
\end{corollary}
\begin{proof}
Restrict to \(a\) and identify it with \(\omega\). Restriction
commutes with generation, gives a subspace on the finite sets, and
preserves the P-property. Thus we may suppose \(I\) nonmeagre.
Fix \(d\in\D(V,V_1)\) and use the array of intervals in place of
the submeasure blocks in Proposition~\ref{prop:array}. Explicitly,
\[
   g_U(n)=\max\big(\{0\}\cup
           \{m:n\leq m\leq d(n),\ [n,m]\in U\}\big)
\]
dominates every old function. Indeed for any old \(f\) above the
identity, \([n,f(n)]\to\varnothing\) in \(X_I\) in \(V\), since
\(H(I)=\Pow(\omega)\) makes the topology on \(\Fin\) the product
topology by \eqref{eq:base}. The sequence stays null by
Lemma~\ref{lem:hit} and Proposition~\ref{prop:null}. Eventually
\(d(n)\geq f(n)\), so \(g_U(n)\geq f(n)\). For each
\(e\in\D(V,V_1)\) the family
\(\{[n,m]: m\geq\max(n,e(n))\}\) has finite intersection with every
old cube. For a generator \(b\), \(e(n)\) eventually reaches the
first omitted point of \(b\) at or above \(n\). At the finitely many
remaining \(n\), the same omitted point bounds the possible \(m\).
The family is closed and misses zero. A basic \(U\) disjoint from
it satisfies \(g_U\leq e\), which proves coinitiality.
\end{proof}

\section{How small can a dominating real be?}\label{sec:cut}
Palumbo \cite[Theorem 4 and Corollary 12]{Palumbo} proved that after one standard
Hechler real the order \((\D(V,V_1),\geq^*)\) is cofinally isomorphic
to \(((\om)^V,\leq^*)\). He also describes a least dominating real
up to composition with old increasing functions for tree Hechler
forcing \cite[Section 5]{Palumbo}. We give the version with persistent
almost disjoint guards. We use eventual equality when passing from
preorders to orders.

\begin{theorem}\label{thm:cut}
After one full \(\Q(\A)\) step the order
\((\D(V,V_1),\geq^*)\) has a cofinal suborder isomorphic to the
strictly increasing functions in \((\om)^V\) under \(\leq^*\).
In particular, for either order of Section~\ref{sec:force},
\[
                   \coin(\D(V,V_1),\leq^*)=\dd^V .
\]
\end{theorem}

\begin{proof}
Choose in \(V\) a partition of \(\omega\) into successive nonempty
finite intervals \(P_k\) such that for every finite \(G\subseteq\A\)
all sufficiently late \(P_k\) have points outside \(\bigcup G\).
For finite \(\A\) use its infinite complement. Otherwise choose
distinct \(A_i\in\A\) for \(i<\omega\), and make \(P_k\) meet each
\(A_i\), \(i\leq k\). For any \(G\) a fixed \(A_i\notin G\) has only
finitely many points in \(\bigcup G\). Let \(B(m)=k\) for \(m\in P_k\).

For an old strictly increasing \(f\) let
\(f^\leftarrow(m)=\min\{k:f(k)\geq m\}\). Put
\[
 j_f(n)=\min\{j\geq1:f(B(\eta(j-1)))\geq n\},
 \qquad y_f(n)=f^\leftarrow(\eta(j_f(n))).
\]
The indices \(j_f(n)\) tend to infinity. For any old \(v\in\om\)
we can raise the bound at each future nonempty stem \(u\) above
\[
                 f\big(\max\{v(i):i\leq f(B(\last u))\}\big)
\]
where \(\last u\) is its final entry. Applying this at the generic
prefix of length \(j_f(n)\) proves \(v\leq^* y_f\) by density.

\subsection*{Order reflection}
If \(f\leq^*g\) then \(j_g(n)\leq j_f(n)\) eventually, and
\(g^\leftarrow(m)\leq f^\leftarrow(m)\) eventually. Hence
\(y_g\leq^* y_f\). Conversely, suppose \(f(k)>g(k)\) infinitely often.
Given a condition of stem \(s\), choose such a \(k\) arbitrarily large.
Append a legal \(m\in P_k\), possible by the choice of the partition.
For \(n=g(k)+1\) we can make all entries of the original stem too
small for either test. Thus \(j_f(n)=|s|+1<j_g(n)\).
Append a legal entry \(u\), followed by a legal entry
\(v>g(f^\leftarrow(u))\). Then
\[
                 y_g(n)\geq g^\leftarrow(v)>f^\leftarrow(u)=y_f(n).
\]
This forces violations arbitrarily far out, as required.

\subsection*{A threshold one level earlier}
Let \(\dot x\) be forced to belong to \(\D(V,V_1)\), using mixing
with \(\eta\) when necessary. Choose a countable elementary \(M\)
as in Lemma~\ref{lem:pure} containing all relevant parameters.
For \(t\in\Inc\) and \(R\) a finite subset of \(\A\cap M\), call
\((t,R)\) bad if for every \(K\) there are \(m,n\geq K\) with
\(t\cat m\in\Inc\), \(m\notin\bigcup R\), and an \(r\) such that
\begin{equation}\label{eq:bad}
            \neg\pure_R(t\cat m,\dot x(n)\geq r).
\end{equation}
For each bad pair take a sequence of witnesses
\((m_i,n_i,r_i)_{i<\omega}\) in \(M\) with both \(m_i,n_i\)
strictly increasing. Thin it so that the set of \(m_i\)'s meets
each member of \(\A\setminus M\) only finitely. As in
Lemma~\ref{lem:pure}, if any member of \(\A\) has infinite intersection
with the original set, choose such a member in \(M\) and retain that
intersection. There are countably many sequences. Take \(b\in(\om)^V\)
such that \(b(n_i)\geq r_i\) eventually on each, by dominating
the corresponding countably many functions extended by zero.

Below any given condition choose \(q=(s,h,G)\), with nonempty stem,
forcing \(\dot x(n)\geq b(n)\) for every \(n\geq N\) for some fixed
\(N\). Put \(R=G\cap M\). For every \(t\) reachable from \(q\),
\((t,R)\) is not bad. Otherwise a sufficiently late witness gives a
reachable child \(t\cat m_i\), since \(m_i\geq h(t)\) and it avoids
\(G\). The extension with that stem and unchanged guards forces
\(\dot x(n_i)\geq r_i\). Lemma~\ref{lem:pure} contradicts
\eqref{eq:bad}.

Assign \(K(t)\) to each such \(t\) by negating badness. Raise
\(h(t)\) to at least \(K(t)\), obtaining \(q_1\leq q\) with the
same stem and guards. In what follows reachability is from \(q_1\).
For every reachable child \(u=t\cat m\) of a reachable \(t\) we have
\[
           (\forall n\geq K(t))(\forall r)\quad
                          \pure_R(u,\dot x(n)\geq r).
\]
The threshold is allowed to depend on the parent \(t\).
Choose a strictly increasing old \(L\) such that
\(L(B(\last t))\geq K(t)\) for every reachable \(t\). There are
only finitely many increasing stems ending in each given block.

\subsection*{Making the witnesses simultaneous}
For each reachable \(u=t\cat m\) strictly extending \(s\), consider
the finite list
\[
                      K(t)\leq n\leq L(B(\last u)).
\]
For these \(u,n\) and all \(r\) choose a witness
\((u,h_{u,n,r},R)\) forcing \(\dot x(n)\geq r\).
There is an old nondecreasing \(z\) tending to infinity so slowly that
for each \(u,n\) on the lists
\begin{equation}\label{eq:slow}
                         h_{u,n,z(a)}(u)\leq a
                         \quad\text{for all large }a .
\end{equation}
Indeed enumerate the pairs, choose strictly increasing thresholds
\(l_r\) above the values for the first \(r\) pairs at argument \(r\),
and set \(z(a)=r\) on \([l_r,l_{r+1})\), with zero before \(l_0\).

Strengthen the numerical bound at each \(u\) so that \eqref{eq:slow}
holds for every permitted next entry \(a\) and every \(n\) on its
list. At each \(v\supseteq u\cat a\) also require the new bound at
\(v\) to be at least \(h_{u,n,z(a)}(v)\) for all these \(n\).
At each node only finitely many ancestors and finite lists are
involved. These changes respect the original stem. Once \(u\cat a\)
has been chosen, the resulting condition forces
\(\dot x(n)\geq z(a)\) for those \(n\). Indeed that child is reachable
from the witness at \(u\), and every further reachable stem is still
reachable from it, since \(R\subseteq G\). Same-stem compatibility
therefore excludes any stronger condition forcing the opposite.
This argument does not require agreement of the bound functions
away from the chosen branch.

For every sufficiently large \(n\), write \(j=j_L(n)\),
\(u=\eta\res j\), \(t=\eta\res(j-1)\). We have \(j>|s|\) and
\[
                K(t)\leq L(B(\last t))<n\leq L(B(\last u)).
\]
The strict inequality follows from minimality of \(j\). Therefore
the strengthened condition forces
\(\dot x(n)\geq z(\eta(j_L(n)))\) eventually.
Choose an old strictly increasing \(f\geq L\) with
\(f^\leftarrow\leq^*z\), for instance by making \(f(r)\) at least
the last \(a\) with \(z(a)\leq r\) whenever there is one. Then
\[
             y_f(n)\leq f^\leftarrow(\eta(j_L(n)))
                       \leq z(\eta(j_L(n)))\leq\dot x(n)
\]
eventually. The construction worked below an arbitrary condition,
which proves cofinality for every name.

Finally, the old increasing functions are cofinal among all old
functions. Their relative cofinality stays \(\dd^V\) by ccc, since a
smaller cofinal family of old functions could be covered by a ground
family still of size less than \(\dd^V\). This gives the equality for
\(\Q(\A)\). For standard Hechler apply the same counting argument to
Palumbo's cofinal isomorphism and the equivalence of the
standard and nondecreasing orders.
\end{proof}

\section{Metrisability after forcing}\label{sec:conclude}
\begin{proof}[Proof of Theorems A and B]
Suppose first that \(b\in I\) bounds \(I\) modulo finite. In every
extension \(J=\{x:x\subseteq^* b\}\). This is an analytic P-ideal.
Equivalently the space is the product of the cube on \(b\) and the
discrete finite sets off \(b\). Each fixed finite pattern off \(b\)
gives an open and closed slice by the cube test, homeomorphic to
\(2^b\). Thus the full space is metrisable and its finite subspace
is first countable.

Suppose there is no such \(b\). If \(I\) is not a P-ideal, apply
Lemma~\ref{lem:old} directly in \(W\). The dominating real from the
first step still dominates every function in \(V\).

Let \(I\) be a P-ideal. This property persists through the ccc
iteration. Theorem~\ref{thm:transfer} applies from \(V\) to \(W\),
including the first step. If \(X_I\) was not first countable,
\(X_J\) cannot be first countable either. Independently, in the two
specified cases of Theorem B, Proposition~\ref{prop:array} or
Corollary~\ref{cor:cat}, followed by Theorem~\ref{thm:cut}, gives the
bound \(\dd^V\) already in \(V_1\). Apply Theorem~\ref{thm:transfer}
from \(V_1\) to \(W\). Generating the ideal twice gives exactly
\(\gen I W\), since each intermediate generator lies in an old one.

These two cases include every remaining possibility when \(X_I\)
was first countable. Indeed Theorem C makes \(H(I)\) analytic in
\(V\). Either \(H(I)=I\) or there is \(a\in H(I)\setminus I\).
This proves both the classification and the character estimates.
The game statements now follow from Proposition~\ref{prop:game}
and Lemma~\ref{lem:old}.
\end{proof}

\subsection{When the old metric survives}\label{sec:cohen}
Consider the harmonic summable ideal
\(I_s=\{a:\sum_{i\in a}(i+1)^{-1}<\infty\}\).
The sum of the weights on the symmetric difference metrises \(I_s\).
There is no largest member modulo finite, since the complement of
each member contains an infinite summable set. After either single
step of Theorem A the generated ideal loses first countability even
on \(\Fin\), and the game is undetermined. All summable sets of the
extension still form an analytic P-ideal, so the two ideals differ.

For comparison, after one Cohen real the ideal generated by \(I_s\)
is metrisable \cite[Proposition~4.9 and p.~14]{GHLS}.
There properness ensures that the generated ideal is still a P-ideal.
Lemma~4.8 of \cite{GHLS} treats old arguments of \(H\), and
Claim~1 in the proof of their Proposition~4.9 identifies the
completion also at new sets. Following a preservation argument of
Tsaban, we separate the two roles of the hypotheses.
We say that a forcing \emph{preserves category} if every
nonmeagre subset of \(\om\) in \(V\) stays nonmeagre as a set of
old points.

\begin{proposition}\label{prop:cohen}
Suppose \(H^V(I)=\Exh^V(\phi)\), where \(\phi\) is a lower
semicontinuous submeasure positive on singletons. In a forcing
extension \(W\) put \(J=\gen I W\) and \(K=\Exh^W(\phi)\), using
\(\phi(a)=\sup_m\phi(a\cap m)\) to interpret the old finite values.
The following are equivalent in \(W\).
\begin{enumerate}
\item The old metric \(d_\phi\) induces the topology of \(X_J\).
\item \(H^W(J)=K\).
\item \(J\) is nonmeagre in \((K,d_\phi)\).
\end{enumerate}
For any choice in \(V\) of the enumerations in
Section~\ref{sec:nonmeagre}, it suffices that the old points of
\(S_I\) remain nonmeagre in \(\om\).
In particular category preservation implies all three.
Whenever they hold,
\((J,\tau_J)\) is metrisable if and only if \(J\) is a P-ideal,
and then \(d_\phi\) metrises the full space.
\end{proposition}
\begin{proof}
Exhaustion of an old set is absolute, so \(J\subseteq K\).
Apply Lemmas~\ref{lem:metric} and~\ref{lem:codes} in \(W\) for
the equivalences, and Lemmas~\ref{lem:tail} and~\ref{lem:metric}
for the assertion about the full space.

The enumerations \(e_n\) remain onto in \(W\), since all finite sets
of integers are old.
The summable bounds in Lemma~\ref{lem:codes} ensure that every
code gives an exhaustive union. Each old code still gives the same
union. Consequently
\[
 S_I^V\subseteq S_J^W.
\]
By Lemma~\ref{lem:codes} the left side is nonmeagre in \(V\).
If it stays nonmeagre in \(W\), the right side is nonmeagre there.
Applying the lemma in \(W\) gives \(H^W(J)=K\), with both sides
computed on all subsets of \(\omega\) in \(W\).
\end{proof}

A countable forcing preserves category by the proof of
Proposition~\ref{prop:collapse} and the P-property by
Section~\ref{sec:dom}. Thus for
a metrisable ground-model ideal the same submeasure gives a metric
on the full generated ideal after any countable forcing.

\subsection{The size of a cofinal family in ZFC}
Here \(\cof(I,\subseteq)\) uses actual inclusion. Boaz Tsaban
independently obtained the lower bound \(\bb\) for the full
metrisable ideal in the next proposition.

\begin{proposition}\label{prop:cof}
The least \(\cof(I,\subseteq)\) for an ideal without a largest
member modulo finite for which \(X_I\) is first countable is \(\bb\).
The same minimum holds if the full ideal must be metrisable.
\end{proposition}
\begin{proof}
If the ideal has a cofinal family of size less than \(\bb\), then
\(H(I)=I\). For each \(a\notin I\), bound the functions
\(k\mapsto\min((a\setminus b)\setminus k)\) simultaneously for
cofinally many \(b\in I\) using such a family. The interval argument
of Lemma~\ref{lem:old} works in the same model. If \(X_I\) is first
countable, Theorem C then makes \(I\) an analytic P-ideal. The row
maxima of Proposition~\ref{prop:array} give
\(\cof(I,\subseteq)\geq\dd\) unless \(I\) is principal modulo finite.

If \(\bb=\dd\), take the ideal of sets finite in every row of
\(\omega\times\omega\). It is an analytic P-ideal by the usual
diagonal union (in row \(n\) take the first \(n+1\) sets).
Row maxima and the initial segments determined by a dominating family
closed under finite changes give cofinality \(\dd\). No single
member bounds the ideal modulo finite, by picking one omitted point
in each row.

For \(\bb<\dd\) use the classical nonmeagre tower construction,
cf.\ \cite[Theorems 4.1--4.2 and the subsequent remark]{BFV}.
Choose a \(\leq^*\)-increasing unbounded family of increasing functions
\(f_\alpha\), \(\alpha<\bb\), by successively bounding earlier functions
and the next member of a fixed unbounded family. Take increasing
\(g\) not eventually dominated by any \(f_\alpha\). Then
\[
 T_\alpha=\{n:g(n)>f_\alpha(n)\},\qquad
 I=\{x:(\exists\alpha<\bb)\ |x\cap T_\alpha|<\aleph_0\}.
\]
The \(T_\alpha\) are infinite and decreasing modulo finite. Thus
\(I\) is a proper P-ideal by regularity of \(\bb\), with cofinality
at most \(\bb\). If it were meagre there would be consecutive finite
intervals \([l_k,l_{k+1})\) partitioning \(\omega\) such that each
\(T_\alpha\) meets all sufficiently late intervals. But
\(h(n)=g(l_{k+2})\) on the \(k\)-th interval would eventually bound
every \(f_\alpha\), by using a point of \(T_\alpha\) in the next
interval. Thus \(I\) is nonmeagre, ruling out a largest member
modulo finite since a proper ideal with such a member is meagre.
Now \(H(I)=\Pow(\omega)\), so Theorem C applies.
\end{proof}

\subsection{Losing metrisability of the full ideal}\label{sec:collapse}
We now fix the ideal and vary the forcing. For an ideal \(I\)
without a largest member modulo finite put
\[
 \add^*(I)=\min\{|\mathcal A|:\mathcal A\subseteq I
              \text{ has no pseudo-union in }I\}.
\]
Write \(\M\) and \(\N\) for the meagre and null ideals, respectively.
The additivity of an ideal is the least size of a subfamily whose
union lies outside the ideal.

\begin{proposition}\label{prop:collapse}
Let \(I\) be a metrisable ideal without a largest member modulo
finite. Suppose that in \(V\)
\[
                    \mu=\add^*(I)<\add(\M).
\]
Then \(\mu\) is the least size in \(V\) of a forcing that can destroy
metrisability of \(J=\gen I W\). The minimum is attained by a
category-preserving forcing. It preserves the old submeasure metric
on the finite sets while the full space fails to be first countable.
\end{proposition}
\begin{proof}
First recall why every forcing \(\mathbb P\) of size less than
\(\add(\M)\) preserves category. This is the small forcing argument
of \cite[Lemma~4]{Mejia} and \cite[Lemma~2.16]{BCM} applied to
membership in coded meagre sets. Suppose \(p\) forces that each
\(\dot U_n\) is dense open in \(\om\). For \(q\le p\) form in \(V\)
\[
 D_{q,n}=\bigcup\{[s]:s\in\omega^{<\omega},\
              (\exists r\le q)\ r\forces [s]\subseteq\dot U_n\}.
\]
Inside the forcing assertion \([s]\) denotes the cylinder in the
extension. Each \(D_{q,n}\) is dense open, since below \(q\) we can
decide a subcylinder of any given cylinder inside \(\dot U_n\).
There are fewer than \(\add(\M)\) such tests, so their intersection
is comeagre in \(V\). From any prescribed old nonmeagre set choose
\(x\) in this intersection. For each \(n\), conditions forcing
\(\check x\in\dot U_n\) are dense below \(p\). Thus \(p\) forces
that \(\check x\) meets all the tests.

By Lemma~\ref{lem:tail}, \(I\) is a P-ideal, so \(\mu>\aleph_0\).
Suppose \(|\mathbb P|<\mu\). For each term of a named sequence in
\(J\), choose a name for an old generator containing it. Maximal
antichains deciding these names collect at most
\(\max\{\aleph_0,|\mathbb P|\}<\mu\) generators in \(V\).
One old pseudo-union bounds them all modulo finite, so \(J\)
is a P-ideal. By Lemma~\ref{lem:metric} and
Proposition~\ref{prop:cohen}, \(J\) remains metrisable.

For the upper bound write \(\Fn(X,Y)\) for the finite partial
functions from \(X\) to \(Y\), ordered by extension. Force with
\(\Fn(\omega,\mu)\). This order has size \(\mu\) and hence preserves
category. The generic union maps \(\omega\) onto \(\mu^V\), since
each argument and each target value can be included by extension.
Thus a ground-model witness \(\mathcal A\) to \(\add^*(I)=\mu\)
becomes countable. Any pseudo-union of \(\mathcal A\) in \(J\) would
be contained in some \(b\in I\), making \(b\) a pseudo-union already
in \(V\). Hence \(J\) fails the P-property. Apply
Proposition~\ref{prop:cohen} and Lemma~\ref{lem:tail}.
\end{proof}

For the harmonic ideal, \(\add^*(I_s)=\add(\N)\)
\cite[Theorem~2.2(i)]{HH}. For example, starting from GCH,
take \(\mu_1=\aleph_1\) and \(\mu_2=\cdots=\mu_9=\aleph_2\) in
\cite[Theorem~3.1]{GKMS}. In the resulting model
\[
 \add(\N)=\aleph_1<\add(\M)=\min\{\bb,\cov(\M)\}=\aleph_2 .
\]
The minimum in Proposition~\ref{prop:collapse} is then \(\aleph_1\).
The witnessing forcing collapses the old \(\omega_1\), so it lies
outside the proper case of \cite[Proposition~4.9]{GHLS}.
The generated ideal is still tall. Indeed, every infinite set in
the extension contains an infinite summable set \(a\). By
Proposition~\ref{prop:cohen}, \(a\in H^W(J)\), so \(J\res a\)
is nonmeagre and must contain an infinite member.

\subsection{A different metric on the finite sets}\label{sec:change}
The example after Proposition~\ref{prop:null} destroys convergence
of the singleton sequence. We now arrange that the finite subspace
still has a countable local base, and compute its new topology.

\begin{proposition}\label{prop:changed-metric}
Let \(V\) be obtained from \(M\) by adding \(\omega_1\) Cohen subsets
\(x_\xi\) of \(\omega\), and let \(I\) be the ideal generated by them
and \(\Fin\) in \(V\). There is a \(\sigma\)-centred forcing over \(V\)
adding an infinite coinfinite \(A\subseteq\omega\) such that, in the
resulting extension \(W\), for \(J=\gen I W\) we have
\[
 H^V(I)=\Pow(\omega)^V,\qquad
 H^W(J)=\{a\subseteq\omega:|a\cap A|<\aleph_0\}.
\]
Both \(X_I\) and \(X_J\) are first countable. The topology of
\(X_I\) is the product topology on \(\Fin\), and that of \(X_J\)
is strictly finer than the product topology in \(W\). Neither
\(I\) nor \(J\) is a P-ideal.
\end{proposition}
\begin{proof}
The ideal generated by \(\omega_1\) mutually Cohen subsets and the
finite sets is nonmeagre in their product extension. This follows
by applying Zhang and Zhang \cite[Lemma~3.1(1)]{ZZ} to the
complementary columns and taking the dual. Indeed, finite unions
of columns are coinfinite, and every meagre set has a meagre Borel
hull coded using only countably many columns. A fresh column avoids
this hull. Thus \(I\) is nonmeagre, and coordinate projections give
\(H^V(I)=\Pow(\omega)^V\).

In \(V\) use conditions \((s,F)\in 2^{<\omega}\times\ft{\omega_1}\).
An extension \((s',F')\) satisfies \(s\subseteq s'\), \(F\subseteq F'\)
and
\[
     \{i:|s|\le i<|s'|,\ s'(i)=1\}
                             \cap\bigcup_{\xi\in F}x_\xi=\varnothing .
\]
Conditions with the same string are centred. This is a presentation
of Mathias--Prikry forcing for the dual filter, cf.\
\cite[Fact~4.6]{BFV}. The Mathias stem is the set of ones of \(s\)
and its reservoir is \((\omega\setminus |s|)\setminus
\bigcup_{\xi\in F}x_\xi\). This map has dense image since the
reservoirs form a filter base and the string can be padded with zeros.
Compatible images allow the longer string with the union of the
supports. Let \(A\) be the set of generic ones and \(B=\omega\setminus A\).
We can always append zeros and can add a one arbitrarily far out
since each finite union of columns is coinfinite. Thus both sets
are infinite. Every index eventually enters the support, so
\(A\cap x_\xi\) is finite for each \(\xi\).

We claim that the restrictions of the columns to \(B\), read in
increasing order, are mutually Cohen over a model between \(M\)
and \(W\) containing \(A\). Work in \(M\). A dense part of the two-step order
consists of conditions
\[
             (s,F,(t_\xi)_{\xi\in F}),\qquad s,t_\xi\in 2^n,
\]
where \(t_\xi\) specifies the first \(n\) bits of \(x_\xi\).
Indeed, first decide the second condition, then enlarge \(F\)
to include the support of the Cohen condition. Append zeros to \(s\)
as necessary and fill the finite rectangle of Cohen bits.
Extensions retain all bits and indices. At each appended position,
simultaneous ones of \(s\) and \(t_\xi\) are forbidden precisely for
previously listed indices \(\xi\).

For \(\xi\in F\) read \(t_\xi\) on the one positions of \(s\)
in increasing order and record the finite set \(e_\xi\) of ranks
where the bit is one. Read it on the zero positions of \(s\) as a
binary word \(u_\xi\). This gives a dense embedding into
\[
 2^{<\omega}\times\Fn(\omega_1,\Fin)\times
                      \Fn(\omega_1\times\omega,2).
\]
The first coordinate is \(s\), the second assigns \(e_\xi\) to
each \(\xi\in F\), and the third lists the bits of the \(u_\xi\).
The extension rule fixes each previously assigned \(e_\xi\)
exactly and permits arbitrary extensions of the \(u_\xi\).
Merging the two lists recovers the original bits, so the map
reflects the order. For density, unify the two finite supports,
lengthen \(s\) to provide enough ones for every prescribed rank and
enough zeros for every prescribed bit, and fill the missing entries.

The product of the first two factors is ccc by the \(\Delta\)-system
lemma. Over
\(M[A,(e_\xi)_{\xi<\omega_1}]\) the last factor therefore adds
\(\omega_1\) Cohen subsets of \(B\), as claimed.
In \(W\) a set \(y\subseteq B\) belongs to \(J\) exactly when it lies
modulo finite in a finite union of restricted columns. Indeed, the
indices and the finite remainder are old, so the corresponding full
columns together with that remainder give an old generator.
A second application of \cite[Lemma~3.1(1)]{ZZ} now gives
nonmeagreness of \(J\res B\) in \(2^B\). Thus \(B\in H^W(J)\).
On the other hand \(J\res A=\ft A\), so the trace on every infinite
subset of \(A\) is meagre. Since \(H^W(J)\) is an ideal containing
\(\Fin\), this proves the displayed formula.

Put
\[
 \phi(a)=\sum_{i\in a}2^{-i-1},\qquad
 \psi(a)=\phi(a)+\mathbf 1_{\{a\cap A\ne\varnothing\}}.
\]
Then \(H^V(I)=\Exh^V(\phi)\) and \(H^W(J)=\Exh^W(\psi)\).
By Lemma~\ref{lem:metric} the two metrics on \(\Fin\) are \(d_\phi\)
and \(d_\psi\). The latter dominates the former, but the singletons
indexed by \(A\) have \(d_\psi\)-distance at least one from zero
while their \(d_\phi\)-distances tend to zero. In particular the
second forcing does not preserve category by Proposition~\ref{prop:cohen}.

Finally, in both models every member of the ideal lies modulo finite
in a finite union of columns. Every other column has infinitely many
points outside this union, so the first \(\omega\) columns have no
pseudo-union.
\end{proof}

\section{The dominating cut after one Laver real}\label{sec:laver}
By Theorem~\ref{thm:cut}, the cut has coinitiality \(\dd^V\) after
one standard Hechler or full Brendle step.
For standard Laver forcing \(\LL\) \cite{Laver}, the ability to
thin each infinite successor set changes the calculation. We first
establish the covering needed for local bases. We then represent
dominating names and calculate which families have coinitial image.

Recall that a condition \(T\in\LL\) is a subtree \(T\subseteq\omega^{<\omega}\)
with a unique stem \(\stem(T)\in T\) comparable with every node of \(T\)
such that for every \(t\in T\) extending \(\stem(T)\) (written
\(t\supseteq\stem(T)\)), the successor set
\(\succset_T(t)=\{m\in\omega:t\cat m\in T\}\) is infinite. We write
\(Q\leq T\) when \(Q\subseteq T\), and \(Q\leq^0 T\) (a \emph{pure
extension}) when \(Q\leq T\) and \(\stem(Q)=\stem(T)\). For \(t\in T\)
put \(T_t=\{u\in T:u\subseteq t\text{ or }t\subseteq u\}\); if
\(t\supseteq\stem(T)\) then \(T_t\in\LL\) has stem \(t\). For an
\(\LL\)-generic filter \(G\) over \(V\), let
\(\ell=\bigcup_{T\in G}\stem(T)\in(\om)^{V[\ell]}\) be the generic
Laver real. A subset \(F\subseteq T\) is an \emph{antichain front} of
\(T\) if its elements are pairwise incomparable, all extend
\(\stem(T)\), and every infinite branch \(x\in[T]\) has a unique prefix
in \(F\).

For each strictly increasing \(f\in(\om)^V\) put
\(f^\leftarrow(m)=\min\{k\in\omega:f(k)\geq m\}\), and in \(V[\ell]\)
define
\begin{equation}\label{eq:laver-map}
 j_f(n)=\min\{j\geq 1:f(\ell(j-1))\geq n\},\qquad
 y_f(n)=f^\leftarrow(\ell(j_f(n))).
\end{equation}
Find the first \(i\) with \(f(\ell(i))\geq n\), then apply the
left inverse to the \emph{next} entry \(\ell(i+1)\). Palumbo \cite[Section~5]{Palumbo} uses
this shift for tree Hechler forcing, with a different convention
at the interval endpoints.

To compare the two settings, put \(d_\ell=y_{\mathrm{id}}\) and
let \(\mathcal S\) consist of the nondecreasing functions in
\((\om)^V\) tending to infinity. For \(u,v\in\mathcal S\) put
\[
 Y_{u,v}=u\circ d_\ell\circ v,\qquad
 v^\dagger(m)=\max\bigl(\{0\}\cup\{k:v(k)\leq m\}\bigr).
\]
Then \(v^\dagger\in\mathcal S\). For \(n>0\),
\(v(n)\leq m\) exactly when \(n\leq v^\dagger(m)\). In particular,
\(f^\leftarrow(m)\leq k\) exactly when \(m\leq f(k)\), so
\[
  (f^\leftarrow)^\dagger=f,\qquad
  y_f=Y_{f^\leftarrow,f^\leftarrow}.
\]
Write \(\Inc_\omega^V\) for the strictly increasing members of
\((\om)^V\). Each \(f\in\Inc_\omega^V\) satisfies \(f(m)\geq m\)
and \(f^\leftarrow(m)\leq m\).

\subsection{Pure decision, covering and continuous reading}
We collect the standard Laver tree tools needed for the lower bound,
the continuum calculation and the preservation of old convergent
sequences.

\begin{lemma}\label{lem:laver-pure}
Let \(R\in\LL\) with stem \(s_0\). Membership in \(V\) in a forcing
statement abbreviates membership in a sufficiently large fixed
ground-model set.
\begin{enumerate}
\item (Pure decision.) For every forcing sentence \(\varphi\), there
is \(Q\leq^0 R\) deciding \(\varphi\).
\item (Pure covering.) If \(R\forces\dot z\in V\), there exist
\(Q\leq^0 R\) and a countable \(X\in V\) such that \(Q\forces\dot z\in X\).
\item (Continuous reading.) If \(R\forces\dot r\in 2^\omega\), there
exist \(T_1\leq^0 R\) and a continuous map \(F:[T_1]\to 2^\omega\)
coded in \(V\) such that \(T_1\forces\dot r=F(\ell)\). In particular
\(\cc^{V[\ell]}=|\cc^V|^{V[\ell]}\).
\end{enumerate}
\end{lemma}
\begin{proof}
For (1), call \(u\in R\) with \(u\supseteq s_0\) \emph{decidable} if
some \(Q\leq^0 R_u\) decides \(\varphi\). If \(s_0\) is not decidable,
then any non-decidable \(u\supseteq s_0\) has only finitely many
decidable children \(u\cat m\), for otherwise infinitely many such
children would share a single truth value and their pure witnesses
would glue to a pure extension of \(R_u\) deciding \(\varphi\).
Recursively discarding decidable children from \(s_0\) yields
\(R'\leq^0 R\) consisting entirely of non-decidable nodes. Choose
\(R''\leq R'\) deciding \(\varphi\); then \(u=\stem(R'')\in R'\) is
decidable via \(R''\leq^0 R'_u\leq^0 R_u\), a contradiction.

The proof of (2) is identical, calling \(u\supseteq s_0\) \emph{good}
if some \(Q\leq^0 R_u\) and countable \(X_u\in V\) satisfy
\(Q\forces\dot z\in X_u\); infinitely many good children glue using
\(\bigcup_m X_{u\cat m}\), and any \(R''\leq R'\) deciding
\(\dot z=v\in V\) gives a good node with singleton cover \(\{v\}\).

For (3), first consider a single integer name. If
\(P\in\LL\) forces \(\dot n\in\omega\), define a partial rank
\(\rk(u)\) on \(\{u\in P:u\supseteq\stem(P)\}\) by setting \(\rk(u)=0\)
when some \(Q\leq^0 P_u\) decides the value of \(\dot n\), and
\(\rk(u)=\alpha\) when \(u\) has no rank \(<\alpha\) and infinitely
many \(m\in\succset_P(u)\) satisfy \(\rk(u\cat m)<\alpha\). Every
\(u\supseteq\stem(P)\) is ranked, else pruning to unranked nodes gives
\(P'\leq^0 P_u\) and an extension \(P''\leq P'\) deciding \(\dot n\)
has \(\rk(\stem(P''))=0\). Induction on \(\rk(u)\) produces
\(Q\leq^0 P_u\) and an antichain front \(F\subseteq Q\) such that
\(Q_w\) decides \(\dot n\) for every \(w\in F\). At rank zero take
\(F=\{u\}\). Otherwise glue the witnesses at infinitely many children
of lower rank and take the union of their fronts. Apply this at the
stem of \(P\).

Now given \(R\forces\dot r\in 2^\omega\), build \(R=P_0\geq^0 P_1\geq^0\cdots\)
and antichain fronts \(G_j\subseteq P_j\) with
\(\min_{v\in G_j}|v|\geq|s_0|+j\), starting with \(G_0=\{s_0\}\).
At stage \(j\), apply the front decision fact to \(\dot r(j)\) on
\((P_j)_v\) for each \(v\in G_j\), obtaining \(Q_v\leq^0(P_j)_v\) and
an antichain front \(F_v\subseteq Q_v\) whose elements decide
\(\dot r(j)\). Set \(P_{j+1}=\bigcup_{v\in G_j}Q_v\) and
\(G_{j+1}=\{w\cat m:v\in G_j,\,w\in F_v,\,m\in\succset_{Q_v}(w)\}\).
Every \(u\in G_{j+1}\) has \(|u|\geq|s_0|+j+1\), and every node
strictly below \(G_{j+1}\) (including all \(w\in F_j^*=\bigcup_{v\in G_j}F_v\))
has its successor set frozen at all stages \(\geq j+1\). Hence
\(T_1=\bigcap_j P_j\leq^0 R\) belongs to \(\LL\), each \(F_j^*\) is an
antichain front of \(T_1\), and \((T_1)_w\forces\dot r(j)=c_{j,w}\in\{0,1\}\)
for each \(w\in F_j^*\). Defining \(F:[T_1]\to 2^\omega\) (coded in
\(V\) by the sequence \(((F_j^*,c_j))_{j<\omega}\)) by
\(F(x)(j)=c_{j,w}\) for the unique \(w\in F_j^*\) with \(w\subset x\)
gives \(T_1\forces\dot r=F(\ell)\), since conditions whose stem extends
a member of \(F_j^*\) are dense below \(T_1\) (and each \(F_j^*\)
remains a front of \(T_1\) in \(V[\ell]\) by absoluteness of
well-foundedness). By density, every real in \(V[\ell]\) has the form
\(F(\ell)\) for one of the at most \(\cc^V\) coded pairs \((T_1,F)\in V\),
so \(|\cc^V|^{V[\ell]}\leq\cc^{V[\ell]}\leq|\cc^V|^{V[\ell]}\).
\end{proof}

For \(1\leq n\leq\omega\) let \(\hh(n)\) be the least size of a
family of dense open sets in the full-support product
\(([\omega]^\omega,\subseteq^*)^n\) whose intersection is not dense.
Here open means closed under strengthening. In this notation
\(\hh=\hh(1)\), and
\[
 \ttt\leq\hw\leq\hh(n)\leq\hh\leq\bb\leq\dd\qquad(1\leq n<\omega).
\]
For the first inequality, meet fewer than \(\ttt\) dense open sets
in succession and take coordinatewise pseudo-intersections at limits
and at the end. This uses only coordinatewise almost inclusion.
The related \cite[Fact 1.2]{GRSS} treats an order that also requires
actual inclusion at all but finitely many coordinates. The next two
inequalities follow by projection. For \(\hh\leq\bb\) see
\cite[Theorem 4.5]{BPS}. Shelah and Spinas \cite[pp.~82--83 and
Theorem 2.2]{SS} discuss the lower bound \(\hw\) for the size of the
old continuum after Laver forcing and prove the upper bounds from
the finite products.

We need a version of the covering argument of Judah, Miller and
Shelah \cite[Lemmas 3.1--3.2]{JMS} that also controls opposite decisions
by conditions with the same stem. This extra conclusion will be used
for names of neighbourhoods. Two such conditions need not be compatible.

\begin{lemma}\label{lem:laver-cover}
Suppose \(p\in\LL\) and \(\kappa<\hw^V\). Given names
\((\dot z_\alpha)_{\alpha<\kappa}\) for ground-model objects below \(p\)
and sentences \((\psi_\alpha)_{\alpha<\kappa}\), there are
\(q\leq^0 p\) and a ground-model sequence of countable sets
\((X_\alpha)_{\alpha<\kappa}\) such that
\begin{enumerate}
\item \(q\forces\dot z_\alpha\in X_\alpha\) for every \(\alpha<\kappa\),
\item for every \(\alpha<\kappa\), no two extensions of \(q\) with
the same stem force opposite truth values of \(\psi_\alpha\).
\end{enumerate}
Consequently all cardinals \(\leq\hw^V\) are preserved, and
\(\cf^{V[\ell]}(\bb^V)\geq\hw^V\).
\end{lemma}
\begin{proof}
Let \(B\) be the splitting nodes of \(p\). In \(V\) use the full
product of \(([\omega]^\omega,\subseteq^*)\) over \(B\), below the
vector \((\succset_p(t))_{t\in B}\). The definition of \(\hw\)
applies below any vector, by adjoining the vectors incompatible with
it to each relative dense open set.

For each \((\alpha,s)\in\kappa\times B\) require of a vector
\(A=(A_t)_{t\in B}\) that some \(P\leq^0 p_s\) decide \(\psi_\alpha\),
force \(\dot z_\alpha\) into a countable ground set, and satisfy
\[
            A_t\subseteq^*\succset_P(t)
             \qquad(t\in P,\ t\supseteq s).
\]
This requirement is open under coordinatewise almost inclusion.
For density, build a tree with stem \(s\) using the intersections
of the proposed coordinates with the successor sets of \(p\).
Apply Lemma~\ref{lem:laver-pure}(1)--(2) to obtain \(P\). Replace
the coordinates at its splitting nodes by the actual successor
sets of \(P\), leaving the remaining coordinates unchanged.

There are at most \(\max\{\aleph_0,|\kappa|\}<\hw^V\) requirements.
Take a vector meeting them all, with witnesses \(P_{\alpha,s}\)
and covers \(X_{\alpha,s}\). Form \(q\leq^0 p\) using
\(A_t\cap\succset_p(t)\) at each retained splitting node.
If \(r\leq q\) has stem \(s\), then \(r\cap P_{\alpha,s}\) is a pure
extension of \(r\), since at each retained node it loses only finitely
many successors. This comparison starts at the \emph{current} stem
\(s\), even if the path to \(s\) used exceptional edges.
Thus \(q\) forces \(\dot z_\alpha\in X_\alpha=\bigcup_{s\in B}X_{\alpha,s}\)
by density. Every \(r\) with stem \(s\) below \(q\) deciding
\(\psi_\alpha\) agrees with \(P_{\alpha,s}\). This proves (1) and (2).

A name for a map from \(\kappa\) to the ordinals thus has range
covered below a stronger condition by a ground set of size at most
\(\max\{|\kappa|,\aleph_0\}\). This rules out a surjection from a
smaller ordinal onto any uncountable cardinal at most \(\hw^V\).
Such a set of ordinals below \(\bb^V\) is also bounded there, by
regularity of \(\bb\) in \(V\). This proves the cofinality assertion.
\end{proof}

\subsection{The coinitiality of dominating reals in a Laver extension}
The order between two compositions can be tested on the entries
of \(\ell\). The two tests concern the first crossing and the value
read at the next entry.

\begin{lemma}\label{lem:laver-basic}
Let \(u,v,a,b\in\mathcal S\). In \(V[\ell]\) the following hold.
\begin{enumerate}
\item For each \(H\in(\om)^V\), eventually
\(\ell(i+1)>H(\ell(i))\).
\item \(Y_{u,v}\in\D(V,V[\ell])\).
\item We have
\[
 Y_{u,v}\leq^*Y_{a,b}\quad\Longleftrightarrow\quad
 \begin{cases}
 v^\dagger(\ell(i))\geq b^\dagger(\ell(i))&\text{eventually},\\
 u(\ell(i))\leq a(\ell(i))&\text{eventually}.
 \end{cases}
\]
In particular for \(f,g\in\Inc_\omega^V\),
\begin{equation}\label{eq:two-tests}
 y_f\leq^* y_g\quad\Longleftrightarrow\quad
 \begin{cases}
 f(\ell(i))\geq g(\ell(i))&\text{eventually},\\
 f^\leftarrow(\ell(i))\leq g^\leftarrow(\ell(i))&\text{eventually}.
 \end{cases}
\end{equation}
Hence \(f\leq^*g\) implies \(y_g\leq^*y_f\).
\end{enumerate}
\end{lemma}
\begin{proof}
For (1), at each nonempty splitting node \(t\) of a given tree
keep only successors greater than \(H(\last t)\). The resulting
pure extension forces the inequality from the end of the stem on.
For \(H=\mathrm{id}\) this gives eventual strict increase of \(\ell\).

For (2), \(d_\ell\) dominates \(V\). Indeed, given an old \(h\), use
(1) with \(H(m)=\max_{k\leq m}h(k)\). For \(j=j_{\mathrm{id}}(n)\)
we have \(j\to\infty\) and \(\ell(j-1)\geq n\), so eventually
\(d_\ell(n)=\ell(j)>H(\ell(j-1))\geq h(n)\).
If \(x\) dominates \(V\), so does \(u\circ x\), by testing \(x\)
against \(u^\dagger\circ h+1\). Also \(x\circ v\) dominates \(V\),
by testing \(x\) against \(H\circ v^\dagger\) and using
\(v^\dagger(v(n))\geq n\). This gives (2).

For (3), put \(S=\{u,a,v^\dagger,b^\dagger\}\). By (1) and eventual
increase of \(\ell\), for all sufficiently large \(i\),
\[
 \max_{r\leq i,\,s\in S}s(\ell(r))
     <\min_{s\in S}s(\ell(i+1)).
\]
Indeed use \(H(m)=\max_{s,t\in S}s^\dagger(t(m))\). The finitely many
initial values are eventually exceeded since every \(s\in S\)
tends to infinity. For \(n>0\) write
\[
 k_v(n)=1+\min\{i:v^\dagger(\ell(i))\geq n\},\qquad
 Y_{u,v}(n)=u(\ell(k_v(n))).
\]
Suppose \(Y_{u,v}\leq^*Y_{a,b}\). If the first test fails at
arbitrarily large \(i\), take \(n=v^\dagger(\ell(i))+1\) at those
indices. Then \(k_b(n)=i+1<k_v(n)\), so the separation above gives
\(Y_{u,v}(n)>Y_{a,b}(n)\) for arbitrarily large \(n\).
For the second test take
\(n=1+\max\{v^\dagger(\ell(i-2)),b^\dagger(\ell(i-2))\}\).
For all large \(i\), both indices equal \(i\), giving
\(u(\ell(i))\leq a(\ell(i))\).

Conversely both indices tend to infinity. The first test implies
\(k_v(n)\leq k_b(n)\) eventually. By the second and monotonicity,
\[
 Y_{u,v}(n)\leq a(\ell(k_v(n)))\leq a(\ell(k_b(n)))=Y_{a,b}(n)
\]
for all large \(n\). Substituting the two left inverses gives
\eqref{eq:two-tests}. Finally, \(f\leq^*g\) implies
\(g^\leftarrow(m)\leq f^\leftarrow(m)\) for large \(m\), by
evaluating at \(f^\leftarrow(m)\). This proves order reversal.
\end{proof}

We shall use the following observation about \(\omega\)-hitting
families, as defined in Section~\ref{sec:force}. For any ground
family \(\mathcal H\subseteq\Pow(\omega)\),
\begin{equation}\label{eq:hit-laver}
 \mathcal H\text{ is }\omega\text{-hitting in }V
 \quad\Longleftrightarrow\quad
 \mathbf 1_{\LL}\forces
   (\exists H\in\mathcal H)(\forall^\infty i)\ \ell(i)\in H .
\end{equation}
For ideals the forward direction is due to Hrušák, Martínez-Ranero,
Ramos-García and Téllez-Nieto \cite[Lemma~4]{HMRT}.
Their proof works for arbitrary families. Given a tree, choose one
\(H\) hitting the successor sets of all its splitting nodes.
Prune each such set to its intersection with \(H\). Conversely, if \((X_i)_{i<\omega}\)
witnesses failure, use a tree with empty stem and successor set
\(X_{e(j)}\) at level \(j\), where \(e\) takes every value infinitely
often. For each \(H\) some \(X_i\cap H\) is finite, and \(\ell(j)\)
tends to infinity even along the levels with \(e(j)=i\). Thus the
tree forces failure of the right hand side.

\begin{theorem}\label{thm:laver-cut}
Let \(V[\ell]\) be a single standard Laver extension of \(V\).
\begin{enumerate}
\item For every \(T\in\LL\) and \(\dot x\) with
\(T\forces\dot x\in\D(V,V[\ell])\), there exist \(T^*\leq T\) and a
strictly increasing \(f\in(\om)^V\) such that
\(T^*\forces y_f\leq^*\dot x\).
\item For every family \(\mathcal F\in V\) of strictly increasing
functions, in \(V[\ell]\) we have
\[
 \{y_f:f\in\mathcal F\}\text{ is coinitial in }(\D(V,V[\ell]),\leq^*)
 \quad\Longleftrightarrow\quad
 \mathcal F\text{ is }\leq^*\text{-unbounded in }V.
\]
More generally, for \(\mathcal Z\subseteq\mathcal S\) in \(V\), the
family \(\{Y_{z,z}:z\in\mathcal Z\}\) is coinitial exactly when
\(\mathcal Z\) has no common \(\leq^*\)-lower bound in \(\mathcal S\).
\item Writing \(M=V[\ell]\), we have
\[
  \hw^V\leq \coin(\D(V,M),\leq^*)=\cf^M(\bb^V)
       \leq |\bb^V|^M=\cc^M=|\hh^V|^M.
\]
Also \(\cc^M=|\hh(n)^V|^M\) for every positive finite \(n\).
\end{enumerate}
\end{theorem}
\begin{proof}
Fix \(T\in\LL\) forcing \(\dot x\in\D(V,V[\ell])\). The proof of (1) has
the same shift by one level as Section~\ref{sec:cut}. We need a
uniform threshold at a parent before we select one of its children.

\emph{Step 1. A uniform threshold.}
For \(R\leq T\) call \(t\in R\) extending \(\stem(R)\) bad in \(R\)
if for every \(K<\omega\) there are \(m\in\succset_R(t)\),
\(n\in\omega\), both at least \(K\), an integer \(r\) and a condition
\(S\leq^0 R_{t\cat m}\) such that \(S\forces\dot x(n)<r\).
Write \(B(R)\) for this set. Shrinking a tree can only remove bad
nodes, since any pure witness in the smaller tree still works in
the larger one.

We claim that some \(T_1\leq T\) has \(B(T_1)=\varnothing\).
Otherwise, for every \(R\leq T\) we can find \(P\leq^0 R\) and an
antichain front \(F\) of \(P\) contained in \(B(R)\). Indeed, give
rank zero to \(B(R)\) and rank the other nodes at or above the stem at the
first ordinal at which infinitely many children have lower rank.
An unranked node has only finitely many ranked children. Pruning
from it to the unranked nodes would give a condition with no bad
nodes, by monotonicity. Induction on the rank of the stem now
gives the required front, stopping at rank zero and otherwise
gluing witnesses on infinitely many children of smaller rank.

Fuse \(T=Q_0\geq^0 Q_1\geq^0\cdots\) with fronts \(G_k\) of \(Q_k\),
starting with \(G_0=\{\stem(T)\}\). At round \(k\), for each
\(v\in G_k\) apply the preceding assertion to \((Q_k)_v\).
Retain the part of the resulting tree up to its front \(F_v\).
Enumerate \(\bigcup_{v\in G_k} F_v\) without repetition as
\((w_{k,j})_{j<\nu_k}\), where \(\nu_k\leq\omega\).
For \(w=w_{k,j}\in F_v\), badness in \((Q_k)_v\) gives distinct
successors \(m_{k,j,i}\) of \(w\) in \(Q_k\), for \(i<\omega\),
and witnesses
\begin{align*}
 u_{k,j,i}&=w\cat m_{k,j,i},&
 S_{k,j,i}&\leq^0(Q_k)_{u_{k,j,i}},\\
 n_{k,j,i}&\geq\max\{k,j,i\},&
 S_{k,j,i}&\forces\dot x(n_{k,j,i})<r_{k,j,i}.
\end{align*}
At each choice take \(K\geq\max\{k,j,i\}\) past all previously
chosen successors of \(w\). At \(w\) we use successors in the
original \(Q_k\), irrespective of the pruning used to find the front.
Grafting the chosen trees gives
\[
 Q_{k+1}=\bigcup_{j<\nu_k,\,i<\omega}S_{k,j,i}\leq^0 Q_k,\qquad
 G_{k+1}=\{u_{k,j,i}:j<\nu_k,\ i<\omega\}.
\]
The minimum front length increases by at least one. Successor sets
strictly below the new front are fixed from this round on, and
the part at each \(u_{k,j,i}\) stays inside \(S_{k,j,i}\).
Thus \(Q_\infty=\bigcap_k Q_k\) is a Laver condition.

In \(V\) set
\[
 b(n)=\max\bigl(\{0\}\cup
    \{r_{k,j,i}:k,j,i\leq n,\ j<\nu_k,\ n_{k,j,i}=n\}\bigr).
\]
Choose \(R\leq Q_\infty\) and \(N\) forcing \(\dot x(n)\geq b(n)\)
for all \(n\geq N\). Choose \(k\geq N\) so large that \(G_{k+1}\)
lies strictly past the stem of \(R\). A branch of \(R\) meets this
front at some \(u=u_{k,j,i}\). Then \(R_u\leq S_{k,j,i}\) forces
\(\dot x(n_{k,j,i})<r_{k,j,i}\leq b(n_{k,j,i})\) at a coordinate
at least \(N\), a contradiction.

\emph{Step 2. A lower bound read from the branch.}
For each \(t\) at or above the stem of \(T_1\), choose a threshold
\(K(t)\) witnessing that \(t\) is not bad. Prune at every such \(t\)
to successors \(m\geq K(t)\) greater than all entries of \(t\).
Call the resulting tree \(T_2\), with stem \(s_2=\stem(T_1)\).
For any \(m\) there are only finitely many nodes properly extending
\(s_2\) with last entry \(m\), since their entries after \(s_2\)
are strictly increasing. Thus some strictly increasing \(L\in(\om)^V\)
satisfies \(L(\last t)\geq K(t)\) for all these nodes.

For every \(u=t\cat m\in T_2\) with \(t\supsetneq s_2\) (equivalently
\(|u|\geq|s_2|+2\)), put
\[
 I_u=\{n\in\omega:L(\last t)<n\leq L(\last u)\}.
\]
Every \(n\in I_u\) satisfies \(n>L(\last t)\geq K(t)\), and
\(m\geq K(t)\). By the choice of \(K(t)\), for any \(R\leq^0(T_2)_u\), any \(n\in I_u\) and any
\(r<\omega\), no pure extension of \(R\) forces \(\dot x(n)<r\), so
Lemma~\ref{lem:laver-pure}(1) yields a pure extension forcing
\(\dot x(n)\geq r\). Chaining this finitely many times across the
finite set \(I_u\), every \(R\leq^0(T_2)_u\) and \(r<\omega\) admit
\(S\leq^0 R\) forcing \((\forall n\in I_u)\,\dot x(n)\geq r\).

Partition \(\omega\) in \(V\) into infinite sets \(D_u\), one for
each \(u\in T_2\) of length at least \(|s_2|+2\). We use each integer
\(k\) as a label at just one node, so one function can bound all the
successor choices.

Construct \(T^*\leq^0 T_2\) by levels, keeping all nodes through
length \(|s_2|+2\). At that length set \(R_u=(T_2)_u\). At each
retained \(u\) of this or greater length we have \(R_u\leq^0(T_2)_u\).
For each \(k\in D_u\) choose \(S_k\leq^0 R_u\) forcing
\((\forall n\in I_u)\,\dot x(n)\geq k\). Choose
\(a_k\in\succset_{S_k}(u)\), strictly increasing as \(k\) runs
through \(D_u\). Keep exactly these successors of \(u\), and put
\(R_{u\cat a_k}=(S_k)_{u\cat a_k}\). Every retained splitting node
still has infinitely many successors, and \((T^*)_{u\cat a_k}\leq S_k\).

Since each \(k\) is used at most once, choose a strictly increasing
\(f\in(\om)^V\) with \(f\geq L\) pointwise and \(f(k)\geq a_k\)
for every used label. Then \(f^\leftarrow(a_k)\leq k\).
To verify the bound, work in \(V[\ell]\) with \(T^*\in G\).
By the pruning of \(T_2\), \(\ell\) increases strictly from index
\(|s_2|\) onward and \(\ell(|s_2|)\) exceeds every stem entry.
For \(n>L(\ell(|s_2|))\), put \(m=j_L(n)\). Then \(m\geq|s_2|+2\)
and \(u=\ell\res m\) satisfies \(n\in I_u\) by minimality of \(m\).
The next entry is \(\ell(m)=a_k\) for some \(k\in D_u\). The
condition \((T^*)_{u\cat a_k}\) belongs to \(G\), since stems of
arbitrarily large length occur in \(G\). Thus
\(\dot x(n)\geq k\geq f^\leftarrow(\ell(m))\).
Because \(f\geq L\) pointwise, \(j_f(n)\leq j_L(n)=m\), and our
pruning ensures \(\ell(j_f(n))\leq\ell(m)\) (even if \(j_f(n)<|s_2|\)).
Therefore
\[
 y_f(n)=f^\leftarrow(\ell(j_f(n)))\leq f^\leftarrow(\ell(m))\leq\dot x(n)
\]
for every \(n>L(\ell(|s_2|))\). This completes (1).

\emph{Which families suffice?}
For (2) we prove the statement for \(\mathcal Z\). The family
\(\mathcal Z\) has a common lower bound \(w\in\mathcal S\) exactly
when \(\{z^\dagger:z\in\mathcal Z\}\) is bounded in \(V\). Indeed,
\(w\leq^*z\) implies \(z^\dagger\leq^*w^\dagger\) by evaluating at
\(z^\dagger(m)\) for large \(m\). Conversely, if \(b\in\Inc_\omega^V\)
bounds the latter family, \(b(z(n))\geq z^\dagger(z(n))\geq n\)
eventually for each \(z\), so \(b^\leftarrow\leq^*z\).
This also gives the asserted specialisation to
\(\mathcal Z=\{f^\leftarrow:f\in\mathcal F\}\).

If \(w\) exists then \(Y_{w,w}\leq^*Y_{z,z}\) for every
\(z\in\mathcal Z\) by Lemma~\ref{lem:laver-basic}(3). Its decrement
by one, truncated at zero, still dominates \(V\), by testing
\(Y_{w,w}\) against \(h+1\) for each old \(h\). No image lies below
this decrement.

Otherwise fix \(g\in\Inc_\omega^V\). By (1) it suffices to force that
some \(Y_{z,z}\leq^*y_g\). Indeed, (1) applies below every condition
forcing that a name dominates \(V\). By Lemma~\ref{lem:laver-basic}(3)
and \eqref{eq:hit-laver}, it is enough that the sets
\[
 \{m:z^\dagger(m)\geq g(m),\ z(m)\leq g^\leftarrow(m)\},
 \qquad z\in\mathcal Z,
\]
form an \(\omega\)-hitting family in \(V\).

Given any sequence \((X_i)_{i<\omega}\) of infinite sets in \(V\), put
\[
 m_i(r)=\min\{m\in X_i:m\geq g(r)\},\qquad
 H(r)=\max_{i\leq r}g(m_i(r)).
\]
Choose one \(z\in\mathcal Z\) with \(z^\dagger(r)>H(r)\) infinitely
often. For fixed \(i\) and such an \(r\geq i\), let \(m=m_i(r)\).
Since \(g(m)\leq H(r)<z^\dagger(r)\) and \(m\geq g(r)\),
\[
 z(m)\leq z(g(m))\leq r\leq g^\leftarrow(m)\leq m .
\]
Thus \(z^\dagger(m)\geq g(m)\) as well. Since \(m\geq r\), infinitely
many members of \(X_i\) pass both tests, as required.

\emph{Calculating the coinitiality.}
For (3), in \(V\) build a \(\leq^*\)-increasing unbounded sequence
\((f_\alpha)_{\alpha<\bb^V}\) of strictly increasing functions.
At each stage bound the earlier functions and the next member of a
fixed unbounded family of size \(\bb^V\), then take a strictly
increasing majorant. In \(M\) the images form a nonincreasing
coinitial chain by Lemma~\ref{lem:laver-basic}(3) and (2) above.
Restricting the indices to any cofinal subset in \(M\) gives the upper
bound \(\cf^M(\bb^V)\).

Conversely, let \(E\subseteq\D(V,M)\) have size below
\(\cf^M(\bb^V)\). For each \(e\in E\) choose \(\alpha_e<\bb^V\)
with \(y_{f_{\alpha_e}}\leq^*e\). A common upper bound
\(\beta<\bb^V\) of these indices gives \(y_{f_\beta}\leq^* e\)
for every \(e\in E\). The function
\(z(n)=\max\{0,y_{f_\beta}(n)-1\}\) still dominates \(V\), since
\(y_{f_\beta}\) dominates \(g+1\) for each old \(g\).
It is eventually strictly smaller than every member of \(E\).
Thus \(E\) is not coinitial. This proves the equality, and
Lemma~\ref{lem:laver-cover} gives its lower bound.

By continuous reading, \(\cc^M=|\cc^V|^M\).
Goldstern, Repický, Shelah and Spinas \cite[Theorem 2.7]{GRSS} give
\(|\cc^V|^M\leq\hh^V\). Taking cardinalities in \(M\) and using
\(\hh^V\leq\bb^V\leq\dd^V\leq\cc^V\) gives
\[
 \cc^M=|\hh^V|^M=|\bb^V|^M=|\dd^V|^M=|\cc^V|^M.
\]
The finite-product refinement is \cite[Theorem 2.2]{SS}.
\end{proof}

In Palumbo's preorder \cite[Section~5]{Palumbo}, a dominating real
\(d\) is least if every dominating \(x\) has \(u\circ d\circ v\leq^*x\)
for some \(u,v\in\mathcal S\). Thus Theorem~\ref{thm:laver-cut}(1)
makes \(d_\ell\) least, even with the same function on both sides.

\subsection{Families chosen in the extension}
For \(\mathcal E\subseteq\Inc_\omega^V\) in \(M=V[\ell]\), the image
is coinitial precisely when for each \(g\in\Inc_\omega^V\) some
\(f\in\mathcal E\) passes \emph{both} tests in \eqref{eq:two-tests}.
This follows from Theorem~\ref{thm:laver-cut}(1) and
Lemma~\ref{lem:laver-basic}(3). The next result shows how the tests
can come apart and why the ground-family hypothesis matters.

\begin{proposition}\label{prop:laver-fibres}
Work in \(M=V[\ell]\).
\begin{enumerate}
\item There is a family \(\mathcal E\subseteq\Inc_\omega^V\) of size
\(\cf^M(\bb^V)\) for which each test can be met separately for every
\(g\), yet no member meets both for \(g(n)=3n\). Its image has no
common lower bound in \(\D(V,M)\) and is not coinitial there.
\item Fix \(g\in\Inc_\omega^V\) and put \(d(n)=g(n)-n\). If \(d\) is bounded,
then for every \(f\in\Inc_\omega^V\) we have \(y_f=^*y_g\) exactly when
\(f=^*g\). If \(d\) is unbounded, the exact fibre
\[
               E_g=\{f\in\Inc_\omega^V:y_f=y_g\}
\]
escapes every old bound, i.e., for each \(h\in(\om)^V\) some
\(f\in E_g\) satisfies \(f\not\leq^*h\). In this case \(E_g\notin V\).
\end{enumerate}
\end{proposition}
\begin{proof}
For (1), fix \(c(n)=3n\). We make one function jump at a chosen
input \(m\), too late to affect its inverse at \(m\). The other jumps
earlier but stays below \(c(m)\) at \(m\).
Given \(g\in\Inc_\omega^V\) and any Laver
tree \(R\), list its splitting nodes with infinite repetitions.
In \(V\) put \(r_0=1\) and choose a successor \(m_i\) of the \(i\)-th
listed node with \(m_i>3(g(r_i)+1)\). Set \(r_{i+1}=m_i+1\). Define
\begin{align*}
 a(n)&=n+\max\bigl(\{0\}\cup\{g(m_i)+1:m_i\leq n\}\bigr),\\
 b(n)&=n+\max\bigl(\{0\}\cup\{m_i:r_i\leq n\}\bigr).
\end{align*}
Both functions are old and strictly increasing. At \(m=m_i\),
\[
 a(m)>g(m),\qquad a(\lceil m/3\rceil)\leq\lceil m/3\rceil+g(r_i)<m,
 \qquad b(m)=2m,\qquad b(r_i)\geq m .
\]
For the second inequality only earlier terms enter the maximum
and \(g(m_j)+1\leq g(r_i)\) for \(j<i\).
Thus \(a^\leftarrow(m)>c^\leftarrow(m)\) while
\(b^\leftarrow(m)\leq r_i<g^\leftarrow(m)\).
Pruning each splitting node to successors in \(\{m_i:i<\omega\}\)
leaves infinitely many choices. On this tree \(a\) passes the first
test for \(g\) and fails the second for \(c\), while \(b\) passes
the second for \(g\) and fails the first for \(c\).

By density such \(a,b\) exist in \(M\) for every old \(g\).
Choose \(G_0\subseteq\Inc_\omega^V\) of size \(\cf^M(\bb^V)\) whose
images form a coinitial chain, as in Theorem~\ref{thm:laver-cut}(3).
Let \(\mathcal E\) contain just the two witnesses chosen for each
\(g\in G_0\). For arbitrary old \(h\) in \(\Inc_\omega^V\), take
\(g\in G_0\) with \(y_g\leq^*y_h\). By \eqref{eq:two-tests}, passing
either test for \(g\) entails passing that test for \(h\).
Yet no \(y_f\) with \(f\in\mathcal E\) is below \(y_c\).
If the images had a common lower bound in the cut, some \(y_h\)
would be below them all by Theorem~\ref{thm:laver-cut}(1).
But the first test for \(g=h+1\) gives an \(f\in\mathcal E\) with
\(f(\ell(i))>h(\ell(i))\) eventually, contradicting \(y_h\leq^*y_f\).
By the lower bound argument in Theorem~\ref{thm:laver-cut}(3),
the image therefore has size at least \(\cf^M(\bb^V)\). Since we
used only two witnesses per chain index, both the image and
\(\mathcal E\) have exactly this size.

For (2), \(d\) is nondecreasing. If bounded, it is eventually
constant. Equality modulo finite of the images gives
\(f(\ell(i))=g(\ell(i))\) eventually by Lemma~\ref{lem:laver-basic}(3).
The nondecreasing function \(n\mapsto f(n)-n\) then takes the same
constant value at arbitrarily large inputs, hence eventually. The
converse follows from order reversal.

Suppose \(d\) is unbounded. Fix an old \(h\) and any \(R\in\LL\).
In \(V\) list the splitting nodes of \(R\) with infinite repetitions.
Choose \(m_i\) among the successors of the \(i\)-th listed node.
Start with \(m_0\) above every entry of the stem and above \(g(0)\).
For \(m>g(0)\) write \(a(m)=g^\leftarrow(m)-1\). At later steps require
\[
 a(m_{i+1})>m_i+1,\qquad
 d(a(m_{i+1}))>\max_{j\leq i}h(m_j+1).
\]
This is possible since both \(a(m)\) and \(d(a(m))\) tend to infinity.
The old function
\[
 f(n)=n+\max\bigl(\{d(n)\}\cup\{h(m_i+1)+1:m_i<n\}\bigr)
\]
is strictly increasing and exceeds \(h\) at each \(m_i+1\).
It agrees with \(g\) on \([0,m_0]\) and on each interval
\([a(m_i),m_i]\), since on the latter interval \(d\) absorbs all
earlier terms in the maximum. Both \(g^\leftarrow(m_i)-1\) and
\(g^\leftarrow(m_i)\) belong to this interval, so
\(f^\leftarrow(m_i)=g^\leftarrow(m_i)\) as well.

Restrict each splitting node to successors in \(\{m_i:i<\omega\}\).
Each retains infinitely many successors. The two functions and their
left inverses agree at every branch entry, including the stem.
By \eqref{eq:laver-map} this tree forces \(y_f=y_g\) pointwise.
Density for each old \(h\) proves the assertion. A singleton is never
coinitial, so Theorem~\ref{thm:laver-cut}(2) gives \(E_g\notin V\).
\end{proof}

Taking \(g(n)=2n\) gives the example in Theorem D. The failure of
order reflection concerns this particular map. Under CH the old
order and the reversed cut both have cofinal chains of type
\(\omega_1\) modulo eventual equality. Indeed choose a cofinal scale
in \(V\) with \(f_\alpha(n)<f_\beta(n)\) eventually for \(\alpha<\beta\).
Lemma~\ref{lem:laver-basic}(3) gives strictness of its images.

For a concrete separation, start with CH and add \(\aleph_2\) Cohen
functions in \(\om\) by finite partial functions. Call the resulting
model \(V\). By ccc, every name for a real can be replaced by one
supported on countably many coordinates. The first \(\aleph_1\) Cohen functions form an unbounded
family, since one outside the support of a proposed bound exceeds
that bound infinitely often. Likewise, for any name for a sequence of \(\aleph_1\)
reals, a Cohen function at a coordinate outside the union of the
supports of its entries escapes every one of them. Thus \(\bb^V=\aleph_1<\dd^V\). Adding one Laver
real now gives \(\coin(\D(V,M),\leq^*)=\aleph_1\). Here
\(|\dd^V|^M=\aleph_1\) as well.

\subsection{Different functions on the two sides}
For old pairs \((u,v)\) the following criterion concerns what the
top condition forces. The choice of the generic can matter.

\begin{proposition}\label{prop:laver-pairs}
Let \(\mathcal R\subseteq\mathcal S^2\) belong to \(V\). For
\(g\in\Inc_\omega^V\) put
\[
 B_g(u,v)=\{m:v(g(m))\leq m,\ u(m)\leq g^\leftarrow(m)\}.
\]
\begin{enumerate}
\item The top condition forces \(\{Y_{u,v}:(u,v)\in\mathcal R\}\)
to be coinitial if and only if for every \(g\in\Inc_\omega^V\)
the family \(\{B_g(u,v):(u,v)\in\mathcal R\}\) is
\(\omega\)-hitting in \(V\).
\item Given any ground family \(\mathcal H\subseteq\Pow(\omega)\),
put
\[
 \mathcal R_{\mathcal H}=\{(u,v)\in\mathcal S^2:
       (\exists H\in\mathcal H)\ B_{\mathrm{id}}(u,v)\subseteq H\}.
\]
In each \(V[\ell]\) its image is coinitial exactly when
\(\ran(\ell)\subseteq^* H\) for some \(H\in\mathcal H\).
\end{enumerate}
\end{proposition}
\begin{proof}
By Lemma~\ref{lem:laver-basic}(3), \(Y_{u,v}\leq^*y_g\) exactly when
\(\ell(i)\in B_g(u,v)\) eventually. Here \(g(\ell(i))>0\) eventually.
Apply \eqref{eq:hit-laver} separately for each \(g\), using
Theorem~\ref{thm:laver-cut}(1) for arbitrary names. This proves (1).

For (2), coinitiality gives a pair whose image is below
\(y_{\mathrm{id}}\), proving necessity. Conversely fix \(H\in\mathcal H\)
and a condition forcing \(\ran(\ell)\subseteq^*H\).
Since \(\ell(i)\to\infty\), densely below this condition we can
decide a cutoff beyond which \(\ell(i)\in H\) and extend the stem
past it. Every successor at or above the new stem belongs to \(H\),
since any such choice could be forced.

Fix \(g\in\Inc_\omega^V\) and any further tree. List its splitting
nodes with infinite repetitions. Choose \(m_i\) among the successors
of the \(i\)-th listed node, requiring \(m_{i+1}>g(g(m_i))\).
In \(V\) put
\[
 u(n)=g^\leftarrow(\min\{m_i:m_i\geq n\}),\qquad
 v(n)=\min\{m_i:g(m_i)\geq n\}.
\]
Both functions belong to \(\mathcal S\). At \(m=m_i\) we have
\(u(m)=g^\leftarrow(m)\) and \(v(g(m))=m\). Moreover
\[
 B_g(u,v)=B_{\mathrm{id}}(u,v)=\{m_i:i<\omega\}\subseteq H .
\]
Indeed \(B_g\subseteq B_{\mathrm{id}}\). For \(n<m_0\) we have
\(v(n)>n\). If \(m_i<n\leq g(m_i)\), then
\(u(n)=g^\leftarrow(m_{i+1})>g(m_i)\). If \(g(m_i)<n<m_{i+1}\),
then \(v(n)=m_{i+1}\). Prune to successors among the \(m_i\) to
force \(Y_{u,v}\leq^*y_g\). Density and
Theorem~\ref{thm:laver-cut}(1) finish the proof.
\end{proof}

For example, let \(\mathcal H\) consist of the set of even integers
alone. The tree allowing only even entries forces coinitiality,
and the tree allowing only odd entries forces its failure.

\subsection{Comparison with the bounding number of the upper cut}
In any of the three one-step extensions \(M\), let \(A\) be the
downward closure under \(\leq^*\) of the old nondecreasing functions
among the nondecreasing functions of \(M\). Write \(u\prec v\) if
\(v(n)-u(n)\to\infty\). In Laflamme's notation
\cite[Definition~4.1]{Laflamme}, \(A^\downarrow\) consists of the
nondecreasing \(v\) with \(u\prec v\) for all \(u\in A\), and
\(\bb^\downarrow(A)\) is the least size of a subfamily with no common
\(\prec\)-lower bound in \(A^\downarrow\). We obtain
\[
 \bb^\downarrow(A)=
 \begin{cases}
    \bb^V & \text{for standard Hechler or full Brendle forcing},\\
    \cf^M(\bb^V) & \text{for standard Laver forcing}.
 \end{cases}
\]

Indeed, \(A^\downarrow\) consists precisely of the nondecreasing
members of \(\D(V,M)\), by taking old nondecreasing majorants and
adding \(n\) to each old test at \(n\).
Every \(x\in\D(V,M)\) has a nondecreasing minorant
\(x_*(n)=\min_{m\geq n}x(m)\) still in the cut, again by testing
against nondecreasing majorants. Also \(\lfloor x_*/2\rfloor\)
belongs to the cut, by doubling the tests, and is \(\prec x_*\).
Consequently \(\bb^\downarrow(A)\) is the least size of a family
in \(\D(V,M)\) with no common \(\leq^*\)-lower bound there.
Indeed one can replace all members by their minorants in one
direction, and replace a common bound \(x\) by
\(\lfloor x_*/2\rfloor\) in the other.

Palumbo gives the Hechler value explicitly in the discussion after
\cite[Corollary~13]{Palumbo}. For full Brendle forcing, the cofinal
isomorphism in Theorem~\ref{thm:cut} gives the same calculation.
A family in the cut can be refined downwards into the coinitial
suborder, and any lower bound can also be refined into that suborder.
Thus the number is the least size of a family of old functions
escaping every old bound, which is \(\bb^V\) by ccc covering.
For Laver forcing the proof of Theorem~\ref{thm:laver-cut}(3)
gives a common lower bound for every family of size below
\(\cf^M(\bb^V)\) and a coinitial
chain of the stated size. No coinitial family has a common lower
bound, by the decrement argument. Proposition~\ref{prop:laver-fibres}(1)
shows that a family with no common lower bound need not be coinitial,
even at this size. Its images \(y_f\) are eventually nondecreasing,
so replacing them by their minorants changes each only finitely
and gives the same example in \(A^\downarrow\).

\subsection{Consequences for bounded topologies after one Laver real}
To apply Corollary~\ref{cor:cat} in \(V[\ell]\) as well as
Proposition~\ref{prop:array}, we include a self-contained verification
that \(\LL\) preserves every \(\omega\)-hitting family (and hence
tallness of every old tall P-ideal). See Dow
\cite[Remark 4 and Lemma 9]{DowLaver} and Chodounský, Guzmán and
Hrušák \cite[Proposition 25]{CGH}. For the latter, take the cofinite
filter and restrict each function of infinite range to an infinite
set on which it is injective.

However, \(\LL\) does not \emph{strongly} preserve \(\omega\)-hitting.
For any proposed countable list of infinite tests for
\(\dot S=\ran(\ell)\), choose a coinfinite old \(X\) meeting each
test infinitely by splitting the tests simultaneously. The tree
branching on \(\omega\setminus X\) forces \(\dot S\cap X=\varnothing\).

\begin{lemma}\label{lem:laver-hit}
Let \(\mathcal X\subseteq[\omega]^\omega\) be an \(\omega\)-hitting
family in \(V\), and suppose \(T\in\LL\) forces that
\((\dot S_i)_{i<\omega}\) is a sequence of infinite subsets of \(\omega\).
There exist \(T^*\leq^0 T\) and a single \(X\in\mathcal X\) such that
\(T^*\forces(\forall i<\omega)\ |\dot S_i\cap X|=\aleph_0\).
In particular, every tall
P-ideal \(I\in V\) generates a tall ideal \(\gen I{V[\ell]}\) in
\(V[\ell]\).
\end{lemma}
\begin{proof}
Let \(s_0=\stem(T)\). Apply the fusion construction of
Lemma~\ref{lem:laver-pure}(3) to all the integer names
\(\dot m_{i,k}=\min(\dot S_i\setminus k)\), enumerating the pairs
\((i,k)\) in a single sequence. Fix \(i\) temporarily and suppress
it from the notation, writing \(\dot S=\dot S_i\). We obtain a common
tree \(T_1\leq^0 T\) and antichain fronts \(F_k^*\subseteq T_1\) such that
\((T_1)_w\forces\dot m_k=n_{k,w}\) for some \(n_{k,w}\geq k\) for every
\(w\in F_k^*\) (in particular \((T_1)_w\forces n_{k,w}\in\dot S\)).

For each \(u\in T_1\) extending \(s_0\) and each \(k<\omega\), let
\(H_{u,k}\) be the antichain front of \((T_1)_u\) consisting of the
minimal nodes \(w\in(T_1)_u\) extending \(u\) that extend some element
\(w_0\in F_k^*\), carrying the label \(n_{k,w}:=n_{k,w_0}\geq k\) (for
the unique such \(w_0\in F_k^*\)), so \((T_1)_w\forces n_{k,w}\in\dot S\).
Then \(W_{u,k}=\{v\in(T_1)_u:(\exists w\in H_{u,k})\,u\subseteq v\subseteq w\}\)
is a well-founded tree in which every internal node
\(v\in W_{u,k}\setminus H_{u,k}\) has successor set \(\succset_{T_1}(v)\).
For \(v\in W_{u,k}\), write \((W_{u,k})_v=\{t\in W_{u,k}:t\supseteq v\}\),
and call a subtree \(R\subseteq(W_{u,k})_v\) with root \(v\) \emph{pure}
(\(R\leq^0(W_{u,k})_v\)) if every \(t\in R\setminus H_{u,k}\) satisfies
\(\succset_R(t)\in[\succset_{T_1}(t)]^\omega\) (so the leaves of \(R\)
are precisely \(L(R)=R\cap H_{u,k}\)).

By induction on the well-founded tree \(W_{u,k}\), we choose one of
the following alternatives, together with its witnesses, at each
\(v\in W_{u,k}\).
\begin{itemize}
\item[(A)] there exist \(c_v\geq k\) and \(R_v\leq^0(W_{u,k})_v\) such
that \(n_{k,w}=c_v\) for all \(w\in L(R_v)\);
\item[(B)] there exist \(R_v\leq^0(W_{u,k})_v\) and a countable family
\(\mathcal B_v\subseteq[\omega]^\omega\) such that for every
\(X\subseteq\omega\) meeting every \(B\in\mathcal B_v\) infinitely,
there is \(R'_v\leq^0 R_v\) with \(n_{k,w}\in X\) for all \(w\in L(R'_v)\).
\end{itemize}
Leaves \(v\in H_{u,k}\) satisfy (A) with \(c_v=n_{k,v}\) and \(R_v=\{v\}\).
At an internal node \(v\in W_{u,k}\setminus H_{u,k}\), if infinitely
many \(m\in\succset_{T_1}(v)\) have \(v\cat m\) in (B), let \(M_v\) be
that set, put \(R_v=\{v\}\cup\bigcup_{m\in M_v}R_{v\cat m}\) and
\(\mathcal B_v=\bigcup_{m\in M_v}\mathcal B_{v\cat m}\); then (B)
holds at \(v\) by gluing the child witnesses \(R'_{v\cat m}\).
Otherwise all but finitely many \(m\in\succset_{T_1}(v)\) lie in
\(M_v=\{m:v\cat m\text{ satisfies (A)}\}\). If some \(c\geq k\) occurs
as \(c_{v\cat m}\) for infinitely many \(m\in M_v\), keeping those
children gives (A) at \(v\). Otherwise
\(B_v=\{c_{v\cat m}:m\in M_v\}\) is infinite, and putting
\(R_v=\{v\}\cup\bigcup_{m\in M_v}R_{v\cat m}\) and
\(\mathcal B_v=\{B_v\}\) gives (B) at \(v\): whenever \(X\cap B_v\) is
infinite, retaining the children with \(c_{v\cat m}\in X\) yields the
desired \(R'_v\leq^0 R_v\).

Restore the index \(i\). At the root \(u\) write \(R_{i,u}^{(k)}\)
for the chosen tree and \(c_{i,u,k}\) or \(\mathcal B_{i,u}^{(k)}\)
for the corresponding data. For each pair \(i,u\) put
\[
 A_{i,u}=\{c_{i,u,k}:k<\omega,\ \text{case (A) was chosen at }u
                      \text{ for }i,k\}.
\]
Take the countable collection of all infinite \(A_{i,u}\), all
members of all \(\mathcal B_{i,u}^{(k)}\) in case (B), and \(\omega\).
Choose one \(X\in\mathcal X\) meeting every set in this collection
infinitely.

For every \(i,u,j\) there is a \(k'\) and a pure subtree of the
corresponding \(W_{u,k'}\) all of whose leaf labels belong to
\(X\setminus j\). If \(A_{i,u}\) is infinite, take
\(c_{i,u,k'}\in X\cap A_{i,u}\) with \(c_{i,u,k'}\geq j\) and use
\(R_{i,u}^{(k')}\). If \(A_{i,u}\) is finite, choose
\(k'>\max(\{j\}\cup A_{i,u})\). Since every constant label is at
least \(k'\), this forces case (B). Use the choice of \(X\) for
\(\mathcal B_{i,u}^{(k')}\).

Finally build \(T_1=Q_0\geq^0 Q_1\geq^0\cdots\) and antichain fronts
\(K_j\subseteq Q_j\) with \(\min_{v\in K_j}|v|\geq|s_0|+j\) and
\((Q_j)_v=(T_1)_v\) for all \(v\in K_j\), starting with \(K_0=\{s_0\}\).
Fix a map \(j\mapsto i(j)\) taking each integer infinitely often.
At stage \(j\) use the data for \(\dot S=\dot S_{i(j)}\).
For each \(v\in K_j\) choose \(k'=k'(v,j)<\omega\) and
\(R'_v\leq^0 W_{v,k'}\) as above with leaves \(L_v=L(R'_v)\), replace
\((Q_j)_v=(T_1)_v\) by \(R'_v\cup\bigcup_{w\in L_v}(T_1)_w\) to form
\(Q_{j+1}\leq^0 Q_j\), and set
\(K_{j+1}=\{w\cat m:v\in K_j,\,w\in L_v,\,m\in\succset_{T_1}(w)\}\). Every
\(u\in K_{j+1}\) has \(|u|\geq|s_0|+j+1\) and \((Q_{j+1})_u=(T_1)_u\)
(because \((T_1)_w\) was grafted intact onto each \(w\in L_v\)), while
every node strictly below \(K_{j+1}\) has its successor set frozen from
stage \(j+1\) onward. Thus \(T^*=\bigcap_j Q_j\leq^0 T_1\leq^0 T\) lies
in \(\LL\). Every branch of \(T^*\) hits some \(v\in K_j\) and then a
leaf \(w\in L_v\), where \((T^*)_w\leq(T_1)_w\) forces
\(n_{k'(v,j),w}\in\dot S_{i(j)}\cap(X\setminus j)\). The leaf
conditions are predense below \(T^*\), since each extension can be
restricted along a branch through such a leaf. Each \(i\) occurs at
arbitrarily late rounds, as required.
\end{proof}

\begin{proof}[Proof of Theorem D]
Put \(M=V[\ell]\) and \(K=\gen I M\). Lemmas~\ref{lem:laver-cover}
and~\ref{lem:laver-basic}, Theorem~\ref{thm:laver-cut} and
Proposition~\ref{prop:laver-fibres} give the cardinal and cut assertions.

If \(I\) is a P-ideal then \(K\) is a P-ideal. Given names for countably
many members of \(K\), choose names for old generators covering them.
Lemma~\ref{lem:laver-cover}(1) covers the generators below a stronger
condition by a ground-model countable family. Its pseudo-union in
\(I\) works for the named sequence. This argument applies below
every condition forcing such a sequence.

\emph{Transfer of character.}
For a P-ideal \(I\) we claim
\[
          \chi_f(K)^M\geq\min\{\chi_f(I)^V,\hw^V\}.
\]
The case \(I=\Fin\) is immediate. Otherwise an infinite member of \(I\)
witnesses non-discreteness in both models. Suppose some \(p\) forces
a local base \((\dot U_i)_{i<\nu}\) at zero in \(X_K\) of smaller
infinite size. We may decide \(\nu\) first, since cardinals up to
\(\hw^V\) are preserved. Old neighbourhoods remain neighbourhoods
by Lemma~\ref{lem:tail}, as each member of \(K\) lies in an old
generator. The same lemma gives the tail requirement for each
\(\dot U_i\) and each \(a\in I\).

Apply Lemma~\ref{lem:laver-cover} to the \(\nu\) sentences
\(F\in\dot U_i\), for \(i<\nu\) and \(F\in\Fin\), with constant
names for the old objects. Below the resulting \(q\leq^0 p\) group
\emph{all} conditions by their countably many possible stems.
These classes meet (1) in the proof of Theorem~\ref{thm:transfer}
because they cover the cone below \(q\), and (2) by agreement at
each stem. Applying that argument with ground model \(V\) and P-ideal \(I\)
gives \(\chi_f(I)^V\leq\nu\), a contradiction.

\emph{Classification and the tail.}
A largest member modulo finite gives metrisability in every extension,
as in Section~\ref{sec:conclude}. If \(I\) is not a P-ideal,
Lemma~\ref{lem:old} applies in \(W\), since the Laver real still
dominates \(V\). Suppose now that \(I\) is a P-ideal without a largest
member modulo finite. If \(X_I\) was not first countable, the transfer
just proved precludes first countability in \(M\). Otherwise Theorem C
makes \(H(I)\) analytic in \(V\), so one of the following estimates
applies.

For analytic \(I\), Proposition~\ref{prop:array} gives
\(\chi_f(K)^M\geq\coin(\D(V,M),\leq^*)\). If \(a\in H(I)\setminus I\),
Lemma~\ref{lem:laver-hit} and Proposition~\ref{prop:null} preserve old
null sequences of finite sets. The interval proof of
Corollary~\ref{cor:cat} gives the same bound, using just this preservation
and the existence of a dominating real. The bound is
\(\cf^M(\bb^V)\geq\hw^V\), in particular uncountable.

Finally \(J=\gen K W\) is a P-ideal by ccc, and
Theorem~\ref{thm:transfer} gives \(\chi_f(J)^W\geq\chi_f(K)^M\).
The game assertions follow from Proposition~\ref{prop:game}
and Lemma~\ref{lem:old}.
\end{proof}

\subsection{Extensions with small ground dominating number and an obstruction}
For models whose bounding number rises strictly above the ground
dominating number or continuum, elementary ZFC arguments already rule
out countable coinitiality and first countability.

\begin{proposition}\label{prop:small-d}
Let \(V\subseteq W\) be transitive models of ZFC.
\begin{enumerate}
\item If \(|\dd^V|^W<\bb^W\), then \(\D(V,W)\neq\varnothing\) and every
countable subset of \(\D(V,W)\) has a strict \(\leq^*\)-lower bound in
\(\D(V,W)\). In particular, \(\coin(\D(V,W),\leq^*)\geq\aleph_1\), so
for every analytic P-ideal \(I\in V\) without a largest member modulo
finite, \(X_{\gen I W}\) is not first countable in \(W\).
\item If \(I\in V\) is any ideal without a largest member modulo finite
such that \(|\cof(I,\subseteq)^V|^W<\bb^W\) (in particular, if
\(|\cc^V|^W<\bb^W\) and \(I\in V\) is arbitrary without a largest
member modulo finite), then \(X_{\gen I W}\) is not first countable in
\(W\) and \((\gen I W,\tau_{\gen I W})\) is not metrisable in \(W\).
\end{enumerate}
\end{proposition}
\begin{proof}
For (1), fix a dominating family \(\mathcal F\in V\) of size \(\dd^V\).
In \(W\), \(|\mathcal F|^W=|\dd^V|^W<\bb^W\), so some \(d\in(\om)^W\)
eventually dominates every \(g\in\mathcal F\), giving
\(d\in\D(V,W)\). Let \((e_m)_{m<\omega}\) be any countable sequence in
\(\D(V,W)\) (padding finite or empty families with \(d\)). For each
\(g\in\mathcal F\), since every \(e_j\) dominates \(g+2\in(\om)^V\),
the function
\[
 \varphi_g(m)=\min\{k\geq m:(\forall j\leq m)(\forall n\geq k)\ e_j(n)>g(n)+1\}
\]
is well-defined in \(W\). As \(|\{\varphi_g:g\in\mathcal F\}|^W\leq|\dd^V|^W<\bb^W\),
choose a strictly increasing \(h\in(\om)^W\) with \(h(0)=0\) eventually
dominating every \(\varphi_g\). Define
\[
 e^*(n)=\max\big(0,\,\min_{j\leq m}e_j(n)-1\big)\qquad
 \text{for }n\in[h(m),h(m+1)).
\]
Given \(g\in\mathcal F\), choose \(M\) so that \(h(m)\geq\varphi_g(m)\)
for all \(m\geq M\). For any \(n\geq h(M)\), taking \(m\geq M\) with
\(n\in[h(m),h(m+1))\), we have \(n\geq\varphi_g(m)\) and hence
\(e_j(n)>g(n)+1\) for all \(j\leq m\), giving \(e^*(n)\geq g(n)+1>g(n)\).
Thus \(e^*\in\D(V,W)\). Given \(m<\omega\), since \(e_m\) dominates the
constant function \(1\in(\om)^V\), choose \(N_m\) so that
\(e_m(n)\geq 1\) for all \(n\geq N_m\). Then for all
\(n\geq\max(h(m),N_m)\), writing \(n\in[h(r),h(r+1))\) with \(r\geq m\)
gives \(e^*(n)\leq\max(0,e_m(n)-1)=e_m(n)-1<e_m(n)\), so \(e^*<^* e_m\).
The consequence for analytic P-ideals now follows from
Proposition~\ref{prop:array}.

For (2), an inclusion-cofinal family \(\mathcal C\in V\) of \(I\) of
size \(\cof(I,\subseteq)^V\) remains inclusion-cofinal in \(\gen I W\),
so \(\cof(\gen I W,\subseteq)^W\leq|\mathcal C|^W<\bb^W\). Moreover
\(\gen I W\) has no largest member modulo finite in \(W\), since any
such member would lie in some \(b\in I\) that would then bound \(I\)
modulo finite in \(V\). Apply Proposition~\ref{prop:cof} in \(W\).
\end{proof}

\begin{remark}\label{rem:q1}
Proposition~\ref{prop:small-d} applies to the full length-\(\omega_2\)
iterated Laver model over CH and to the Michael-space-free model of
Fernandes and Mezabarba \cite[Theorem 1.1]{FM}, both of which satisfy
\(\cc^V=\aleph_1<\bb^W=\aleph_2\). By contrast, the value of
\(\coin(\D(V,V[G]),\leq^*)\) after a single step of the dominating
Laver-property forcing \(\Q_1\) of \cite[Theorem 1.5 and Section 3]{FM}
is not determined by this argument. In that order, conditions are \(I\)-positive-branching
trees on \(\Omega^{<\omega}\) where \(\Omega\) consists of nonempty
finite subsets \(e\) of the countable set \(D\) of finite nondecreasing
sequences (identified with sequences in \(L\subseteq(\omega+1)^\omega\)
equal to \(\omega\) from \(|t|\) onward). Write \(\mathrm{Mon}\) for
the nondecreasing functions in \(\om\), \(L=\mathrm{Mon}\cup D\)
and \(U_e=\bigcup_{t\in e}\{y\in L:y\leq t\}\), with pointwise order. The generic sequence
\((e_i)_{i<\omega}\) gives a compact set
\(K=\bigcap_{i<\omega}U_{e_i}\subseteq\mathrm{Mon}\)
with canonical dominating real
\(d(n)=\max(\{n\}\cup\{y(n):y\in K\})\) \cite[p.~7]{FM}.
Setting \(\lambda(e)=\min\{|t|:t\in e\}\), for each \(k<\omega\) the
open lower set \(\{y\in L:y(k)<\omega\}\supseteq\mathrm{Mon}\) witnesses
that \(\{e\in\Omega:\lambda(e)\leq k\}\) belongs to their ideal \(I\),
since \(U_e\) for such an \(e\) contains a padded \(t\) with
\(t(k)=\omega\), contrary to \cite[Section 3, (9)]{FM} for this open
set. Thus \(\lambda(e)\) is unbounded on every \(I\)-positive set. Yet each
single child \(s\cat e\) already forces
\(d(n)\leq\max(\{n\}\cup\{t(n):t\in e\})\) for all \(n<\lambda(e)\),
so every node at or above the stem is bad in the sense of Step 1 of
Theorem~\ref{thm:laver-cut}, using any fixed enumeration of \(\Omega\).
Indeed one may take \(n=\lambda(e)-1\) for arbitrarily large
\(\lambda(e)\) and choose the index of \(e\) arbitrarily large as well.
The infinitely many children selected in the fusion there need not
form a positive set here.
\end{remark}

\section{A boundary for the game on orthogonal ideals}\label{sec:orth}
For a family \(\mathcal D\) of subsets of a countable set let
\(\mathcal D^\perp\) consist of the sets meeting each member only
finitely. These ideals satisfy \(H(I)=I\), since any positive set
meets some \(D\in\mathcal D\) infinitely, and the ideal on that
restriction is meagre. One might therefore try to replace analyticity
in Corollary~\ref{cor:analytic} simply by \(H(I)=I\).

The next application of the classical \(\alpha_i\)-space and
\(\gamma\)-set results shows a difficulty with that proposal.
The graph construction is related to Nyikos's examples
\cite{Nyikos}, the fan of Miller and Tsaban
\cite[Definition 4.1 and Corollary 4.3]{MT}, and the finite-set games
of Gruenhage and Szeptycki \cite[Example 3 and Theorems 11 and 17]{GS}.
We give the translation into
the bounded topology, since removing entire rows as neighbourhood
requirements would change the sequence argument.

\begin{theorem}\label{thm:orth}
The statement that II wins on \(X_I\) for every non-P-ideal
\(I=\mathcal D^\perp\) holds in the Laver model and fails under
\(\mathfrak p=\bb\). In the latter case such an ideal can have an
undetermined game.
\end{theorem}
\begin{proof}
For the first assertion let \(I=\mathcal D^\perp\), and suppose II
has no winning strategy. Consider \(Y=\omega\cup\{\infty\}\) with
the integers isolated and neighbourhoods of \(\infty\) given by
complements of members of \(I^\perp\). An infinite set converges to
\(\infty\), in the sense of its injective enumeration, precisely when
it belongs to \(I=I^{\perp\perp}\). This is a Fréchet space, since an
accumulating set lies outside \(I^\perp\) and contains an infinite
subset in \(I\).

Given infinite \(a_n\in I\), II can cycle through the \(a_n\),
visiting each infinitely often and choosing unused singletons from
the designated set in the current neighbourhood. These are legal
choices by the cube test. Some play defeats this strategy. The set
of points chosen belongs to \(I\), since for each \(D\in\mathcal D\)
avoiding \(D\) is a neighbourhood requirement in \(X_I\). Indeed it
is clopen on each cube, where \(D\) leaves only finitely many
coordinates to test. Thus \(Y\) is an \(\alpha_2\)-space. There is
a convergent set meeting each of the given convergent sets infinitely.
Dow's theorem \cite[Theorem 5]{DowLaver} gives \(\alpha_1\) in the
Laver model, so one convergent set almost contains every \(a_n\).
This is the required P-property.

Now assume \(\mathfrak p=\bb\), where \(\mathfrak p\) denotes the
pseudointersection number. The tower number is then also \(\bb\),
since \(\mathfrak p\leq\mathfrak t\leq\bb\). By Orenshtein and Tsaban
\cite[Lemma 3.3 and Theorem 3.6]{OT} take \(T\subseteq[\omega]^\omega\)
unbounded in increasing enumeration such that \(Z=T\cup\Fin\),
as a subspace of \(2^\omega\), satisfies \(S_1(\Omega,\Gamma)\).
In particular from a sequence of open covers by proper sets, each
cover containing a member covering any prescribed finite subset of
\(Z\), one can choose one set per cover so the chosen family is
infinite and every point belongs to all but finitely many of its
distinct members.

Write \(t(n)\) for the \(n\)-th entry of \(t\), enumerated from zero
when defined, and put
\[
 D_t=\{(n,t(n)-n):n<|t|\},\qquad
 I=\{D_t:t\in Z\}^{\perp}\quad\text{on }\omega\times\omega.
\]
All rows are in \(I\). A pseudo-union would contain each row
cofinitely. Taking one plus the largest omitted column in each row
(zero if none) and adding the row number would give an eventual
upper bound for all enumerations in \(T\), since the pseudo-union
meets each \(D_t\) only finitely. Hence \(I\) is not a P-ideal.

Given a proposed strategy for II, recursively keep one witnessing
move for each possible reply at each retained history. If the empty
reply is possible, keep just that reply. At any other node, the
nonempty finite replies \(F\) give an open cover by
\[
                          O_F=\{t\in Z:F\cap D_t=\varnothing\}.
\]
Cell membership is clopen in the parameter, and each cell occurs in
some \(D_t\) with \(t\) finite, so all \(O_F\) are proper. Each finite
subset of \(Z\) is covered by one \(O_F\), since avoiding the union of
finitely many graphs is a neighbourhood requirement.

There are countably many nodes. If there are covers, list them with
infinite repetitions. Enumerate all distinct cover elements and at
step \(j\) remove the first \(j\) from that cover. The finite-subset
property persists by adding one point outside each removed element
to the finite test. Apply \(S_1(\Omega,\Gamma)\). Each chosen set can
occur only finitely often, so every \(t\) belongs to the chosen
sets at all sufficiently late indices. Follow a branch, always taking
a selected reply for the current node at an index larger than the
previously used ones, or the empty reply at an empty-reply node.
The branch is a legal play. Each graph meets only finitely many
replies, so their union belongs to \(I\). They also tend pointwise
to zero since the graphs cover all cells. The branch converges within
one cube, defeating II. The case of no covers uses just empty replies.
Finally I cannot win by Theorem C, since \(H(I)=I\) is not a P-ideal.
\end{proof}

\section*{Provenance}
Hernández-Hernández, Hrušák and Rivas-González introduced the
bounded topology and asked for a metrisability criterion
\cite[Question~7.6]{HHR}. Section~\ref{sec:cubes} follows the gap
and completion results of Todorčević \cite{TodorMet} and Guzmán,
Hrušák, Landeros and Sáenz \cite{GHLS}. The full text of
\cite{TodorMet} was unavailable, so the precise overlap with Theorem C
remains open. The game discussion concerns version 1 of \cite{GHLS}.

I thank Boaz Tsaban for sharing his independent results and proofs
after the first version appeared. The nonmeagreness criterion and
the proof of Lemma~\ref{lem:codes} adapt his block construction.
His observation that the P-property is the remaining condition for
full metrisability under category preservation led to the formulation
of Proposition~\ref{prop:cohen}.

The forcing proofs use Brendle's rank \cite{Brendle},
Palumbo's shift \cite{Palumbo}, the pruning and preservation
arguments of \cite{HMRT,CGH} and the covering and collapse results
of \cite{JMS,GRSS,SS}. The proof of Theorem A does not use the
compact separation theorem of \cite{Yoffe}.


\begin{thebibliography}{99}
\raggedright
\bibitem{BPS}
B. Balcar, J. Pelant and P. Simon,
\href{https://doi.org/10.4064/fm-110-1-11-24}{\emph{The space of
ultrafilters on \(\mathbb N\) covered by nowhere dense sets}},
Fund. Math. \textbf{110} (1980), no.~1, 11--24.

\bibitem{BD}
J. E. Baumgartner and P. Dordal,
\href{https://doi.org/10.2307/2273792}{\emph{Adjoining dominating
functions}}, J. Symbolic Logic \textbf{50} (1985), 94--101.

\bibitem{Brendle}
J. Brendle, \href{https://doi.org/10.4153/CMB-1999-002-2}{\emph{Dow's
principle and \(Q\)-sets}}, Canad. Math. Bull. \textbf{42} (1999), 13--24.

\bibitem{BCM}
J. Brendle, M. A. Cardona and D. A. Mejía,
\href{https://doi.org/10.1016/j.apal.2020.102856}{\emph{Filter-linkedness
and its effect on preservation of cardinal characteristics}},
Ann. Pure Appl. Logic \textbf{172} (2021), 102856.
Numbering as in \href{https://arxiv.org/abs/1809.05004v2}{arXiv:1809.05004v2}.

\bibitem{BFV}
J. Brendle, B. Farkas and J. Verner,
\href{https://doi.org/10.1017/jsl.2017.52}{\emph{Towers in filters,
cardinal invariants, and Luzin type families}}, J. Symbolic Logic
\textbf{83} (2018), 1013--1062.
Numbering as in \href{https://arxiv.org/abs/1605.04735v1}{arXiv:1605.04735v1}.

\bibitem{BH}
J. Brendle and M. Hrušák,
\href{https://doi.org/10.2178/jsl/1245158099}{\emph{Countable
Fréchet Boolean groups: an independence result}},
J. Symbolic Logic \textbf{74} (2009), 1061--1068.
\href{https://www.matmor.unam.mx/~michael/reprints_files/Brendle-Hrusak.pdf}{Author version}.

\bibitem{BJS}
J. Brendle, H. Judah and S. Shelah,
\href{https://arxiv.org/abs/math/9211202}{\emph{Combinatorial properties
of Hechler forcing}}, Ann. Pure Appl. Logic \textbf{58} (1992), 185--199.

\bibitem{CGH}
D. Chodounský, O. Guzmán and M. Hrušák,
\href{https://doi.org/10.1007/s00153-016-0476-9}{\emph{Mathias--Prikry
and Laver type forcing; summable ideals, coideals, and \(+\)-selective
filters}}, Arch. Math. Logic \textbf{55} (2016), no.~3--4, 493--504.
Numbering as in \href{https://arxiv.org/abs/1501.02400v3}{arXiv:1501.02400v3}.

\bibitem{DowLaver}
A. Dow,
\href{https://doi.org/10.1090/S0002-9939-1990-0975638-7}{\emph{Two
classes of Fréchet--Urysohn spaces}},
Proc. Amer. Math. Soc. \textbf{108} (1990), 241--247.

\bibitem{Dow}
A. Dow,
\href{https://doi.org/10.4153/CMB-1997-050-0}{\emph{On compact separable
radial spaces}}, Canad. Math. Bull. \textbf{40} (1997), 422--432.

\bibitem{DowNotes}
A. Dow, \href{https://www.fields.utoronto.ca/programs/scientific/12-13/forcing/oct2.pdf}{\emph{Course on forcing, notes of 2 October}},
Fields Institute, 2012, pp.~8--9.

\bibitem{FM}
G. Fernandes and R. M. Mezabarba,
\emph{The existence of Michael spaces is independent of ZFC}, preprint,
21 December 2026, \href{https://arxiv.org/abs/2612.35402v1}{arXiv:2612.35402v1}.

\bibitem{Scale}
R. Figueroa-Sierra, O. Guzmán, M. Hrušák and A. Kwela,
\href{https://doi.org/10.1016/j.topol.2026.109901}{\emph{Are scales Fréchet?}}
Topology Appl. \textbf{391} (2026), 109901.
Numbering as in \href{https://arxiv.org/abs/2603.15567v2}{arXiv:2603.15567v2}.

\bibitem{GKMS}
M. Goldstern, J. Kellner, D. A. Mejía and S. Shelah,
\href{https://doi.org/10.4171/JEMS/1178}{\emph{Cichoń's maximum without
large cardinals}}, J. Eur. Math. Soc. \textbf{24} (2022), 3951--3967.
Numbering as in \href{https://arxiv.org/abs/1906.06608v2}{arXiv:1906.06608v2}.

\bibitem{GRSS}
M. Goldstern, M. Repický, S. Shelah and O. Spinas,
\href{https://doi.org/10.1090/S0002-9939-1995-1233972-4}{\emph{On tree
ideals}}, Proc. Amer. Math. Soc. \textbf{123} (1995), no.~5, 1573--1581.
Also \href{https://arxiv.org/abs/math/9311212}{arXiv:math/9311212}.

\bibitem{Gruenhage}
G. Gruenhage,
\href{https://doi.org/10.1016/0016-660X(76)90024-6}{\emph{Infinite
games and generalizations of first-countable spaces}},
General Topology Appl. \textbf{6} (1976), 339--352.

\bibitem{GS}
G. Gruenhage and P. J. Szeptycki,
\href{https://doi.org/10.1016/j.topol.2003.09.014}{\emph{Fréchet--Urysohn
for finite sets}}, Topology Appl. \textbf{151} (2005), 238--259.
\href{https://www.auburn.edu/~gruengf/papers/fufrev2.pdf}{Author version}.

\bibitem{GHLS}
O. Guzmán, M. Hrušák, E. Landeros and L. Sáenz,
\emph{The bounded topology on P-ideals}, preprint,
17 December 2026, \href{https://arxiv.org/abs/2612.28962v1}{arXiv:2612.28962v1}.

\bibitem{HH}
F. Hernández-Hernández and M. Hrušák,
\href{https://doi.org/10.4153/CJM-2007-024-8}{\emph{Cardinal invariants
of analytic P-ideals}}, Canad. J. Math. \textbf{59} (2007), 575--595.

\bibitem{HHR}
F. Hernández-Hernández, M. Hrušák and N. J. Rivas-González,
\href{https://doi.org/10.1016/j.topol.2025.109517}{\emph{The bounded
topology}}, Topology Appl. \textbf{379} (2026), 109517.
\href{https://computo.fismat.umich.mx/~fhernandez/Papers/tau_bd.pdf}{Author copy}.

\bibitem{HMRT}
M. Hrušák, C. A. Martínez-Ranero, U. A. Ramos-García and O. A. Téllez-Nieto,
\href{https://doi.org/10.1007/s00153-012-0321-8}{\emph{Intersection
numbers of families of ideals}}, Arch. Math. Logic \textbf{52}
(2013), no.~3--4, 403--417.

\bibitem{HR}
M. Hrušák and U. A. Ramos-García,
\href{https://doi.org/10.1016/j.aim.2014.05.009}{\emph{Malykhin's
problem}}, Adv. Math. \textbf{262} (2014), 193--212.
\href{https://www.matmor.unam.mx/~michael/preprints_files/Frechet-malykhin.pdf}{Author version}.

\bibitem{JMS}
H. Judah, A. W. Miller and S. Shelah,
\href{https://doi.org/10.1007/BF01269943}{\emph{Sacks forcing, Laver
forcing, and Martin's axiom}}, Arch. Math. Logic \textbf{31} (1992),
no.~3, 145--161.

\bibitem{Laflamme}
C. Laflamme,
\href{https://doi.org/10.1002/malq.19940400208}{\emph{Bounding and
dominating number of families of functions on \(\omega\)}},
Math. Logic Quart. \textbf{40} (1994), no.~2, 207--223.
Numbering as in \href{https://arxiv.org/abs/math/9304204}{arXiv:math/9304204}.

\bibitem{Laver}
R. Laver,
\href{https://doi.org/10.1007/BF02392416}{\emph{On the consistency of
Borel's conjecture}}, Acta Math. \textbf{137} (1976), 151--169.

\bibitem{Mejia}
D. A. Mejía,
\href{https://doi.org/10.1007/s00153-012-0315-6}{\emph{Matrix iterations
and Cichoń's diagram}}, Arch. Math. Logic \textbf{52} (2013), 261--278.
Numbering as in \href{https://arxiv.org/abs/1211.5209v2}{arXiv:1211.5209v2}.

\bibitem{MT}
A. W. Miller and B. Tsaban,
\emph{Point-cofinite covers in the Laver model},
\href{https://arxiv.org/abs/0910.4063v2}{arXiv:0910.4063v2}, 2010.

\bibitem{Nyikos}
P. J. Nyikos,
\href{https://doi.org/10.1016/0166-8641(92)90021-Q}{\emph{Subsets of
\(\omega^\omega\) and the Fréchet--Urysohn and \(\alpha_i\)-properties}},
Topology Appl. \textbf{48} (1992), 91--116.

\bibitem{OT}
T. Orenshtein and B. Tsaban,
\href{https://doi.org/10.1090/S0002-9947-2011-05228-1}{\emph{Linear
\(\sigma\)-additivity and some applications}},
Trans. Amer. Math. Soc. \textbf{363} (2011), 3621--3637.
\href{https://u.cs.biu.ac.il/~tsaban/Pdf/PublishedBackUp/LinSAddBU.pdf}{Author copy}.

\bibitem{Palumbo}
J. Palumbo,
\href{https://doi.org/10.2178/jsl.7801190}{\emph{Unbounded and
dominating reals in Hechler extensions}},
J. Symbolic Logic \textbf{78} (2013), 275--289.
Numbering as in \href{https://arxiv.org/abs/1201.2932v1}{arXiv:1201.2932v1}.

\bibitem{SS}
S. Shelah and O. Spinas,
\href{https://doi.org/10.4064/fm-158-1-81-93}{\emph{The distributivity
numbers of finite products of \(\Pow(\omega)/\mathrm{fin}\)}},
Fund. Math. \textbf{158} (1998), no.~1, 81--93.
\href{https://matwbn.icm.edu.pl/ksiazki/fm/fm158/fm15817.pdf}{Journal PDF}.

\bibitem{Solecki}
S. Solecki,
\href{https://doi.org/10.1016/S0168-0072(98)00051-7}{\emph{Analytic
ideals and their applications}}, Ann. Pure Appl. Logic \textbf{99}
(1999), 51--72.

\bibitem{TodorGaps}
S. Todorčević,
\href{https://doi.org/10.4064/fm-150-1-55-66}{\emph{Analytic gaps}},
Fund. Math. \textbf{150} (1996), 55--66.

\bibitem{TodorMet}
S. Todorčević,
\href{https://doi.org/10.1090/proc/17650}{\emph{Hausdorff gaps and
metrizable ideals}}, Proc. Amer. Math. Soc. \textbf{154} (2026), no.~7, 3143--3152.

\bibitem{Yoffe}
L. Yoffe, \emph{A compact separation gap in Brendle's model},
\href{https://arxiv.org/abs/2612.21891v1}{arXiv:2612.21891v1}, 2026.

\bibitem{ZZ}
H. Zhang and S. Zhang,
\href{https://doi.org/10.1002/malq.202300008}{\emph{Filter-Menger set
of reals in Cohen extensions}}, Math. Logic Quart. \textbf{70}
(2024), 224--232.
Numbering as in the
\href{https://www.researchgate.net/publication/382289229_Filter-Menger_set_of_reals_in_Cohen_extensions}{authors' manuscript}.
\end{thebibliography}
\end{document}